\documentclass[a4paper,12pt]{article}

\usepackage[T1]{fontenc}
\usepackage[utf8]{inputenc}
\usepackage[english]{babel}
\usepackage[inline,shortlabels]{enumitem}
\usepackage{amsmath}
\usepackage{amssymb}
\usepackage{amsthm}
\usepackage[noadjust]{cite}
\usepackage[a4paper,total={6in,9in}]{geometry}
\usepackage[colorlinks,citecolor=blue]{hyperref}
\usepackage[capitalize,noabbrev,nameinlink]{cleveref}
\usepackage{xcolor}
\usepackage{longtable}
\usepackage{tikz,pgfplots,pgfplotstable}
\usetikzlibrary{patterns}
\usepackage{algorithmic}
\usepackage{marginnote}
\usepackage[labelformat=simple]{subcaption}

\setlist{font=\normalfont,topsep=1ex,parsep=0ex}

\setlist[enumerate]{label=(\alph*)}

\numberwithin{equation}{section}
\numberwithin{table}{section}    
\numberwithin{figure}{section}

\crefname{figure}{Figure}{Figures}
\crefname{table}{Table}{Tables}
\crefname{assumption}{Assumption}{Assumptions}
\Crefname{ALC@unique}{Step}{Steps}

\newlist{alglist}{enumerate}{1}
\setlist[alglist]{topsep=1ex,parsep=0ex,leftmargin=*,label=\textbf{Step~\arabic*.}}

\newcommand{\R}{\mathbb{R}}

\newcommand\norm[1]{\left\Vert#1\right\Vert}
\newcommand{\N}{\mathbb{N}}

\newcommand{\K}{\mathcal{K}}

\DeclareMathOperator{\dist}{dist}

\newcommand{\dom}{\operatorname{dom}}

\newtheoremstyle{bolddef}{}{}{\normalfont}{}{\bfseries}{.}{ }{\thmname{#1}\thmnumber{ #2}\thmnote{ (#3)}}

\newtheoremstyle{boldplain}{}{}{\itshape}{}{\bfseries}{.}{ }{\thmname{#1}\thmnumber{ #2}\thmnote{ (#3)}}

\theoremstyle{bolddef}
\newtheorem{definition}{Definition}[section]
\newtheorem{algorithm}{Algorithm}[section]
\newtheorem{assumption}{Assumption}[section]

\newtheorem{corollary}{Corollary}[section]
\theoremstyle{boldplain}
\newtheorem{lemma}{Lemma}[section]
\newtheorem{theorem}{Theorem}[section]
\newtheorem{proposition}{Proposition}[section]

\usepackage{appendix}
\usepackage{arydshln}
\usepackage{graphicx}
\usepackage{multirow}

\newlength\figureheight
\newlength\figurewidth

\pgfplotsset{width=7cm,compat=1.3}

\usepackage{algorithm}

\definecolor{todocolor}{rgb}{1.0,0.0,0.0}

\newcommand\email[1]{\href{mailto:#1}{\texttt{#1}}}

\newcommand{\orcid}[1]{ORCID: \href{https://orcid.org/#1}{#1}}

\newcommand{\mscLink}[1]{\href{http://www.ams.org/mathscinet/msc/msc2020.html?t=#1}{#1}}

\begin{document}

\title{
	\bfseries
Convergence theory of Grippo-type nonmonotone proximal gradient methods under local Lipschitz continuity and the Kurdyka--{\L}ojasiewicz property
	}

\author{Xiaoxi Jia%
	\thanks{%
	Chemnitz University of Technology,
		Germany,
		\email{xiaoxijia26@163.com},
		\orcid{0000-0002-7134-2169}
	}
       \hspace*{-4mm} \and \hspace*{-4mm}
	Kai Wang%
	\thanks{%
		Nanjing University of Science and Technology,
		School of Mathematics and Statistics,
		210094 Nanjing,
		China,
		\email{wangkaihawk@njust.edu.cn}
	}
	}

\maketitle
{
\small\textbf{\abstractname.}
The proximal gradient method is a standard approach for solving composite minimization problems in which the objective function is the sum of a continuously differentiable function and a lower semicontinuous, extended-valued function.  Traditional convergence theory for both monotone and nonmonotone variants relies heavily on global Lipschitz continuity of the gradient of the smooth component of the objective function. By relaxing global smoothness to local smoothness, we establish the subsequential convergence of Grippo-type nonmonotone proximal gradient methods under the same assumptions required for average-type (ZH-type) proximal gradient methods. Under the Kurdyka--{\L}ojasiewicz (KL) property, recent work has shown that monotone proximal gradient methods and nonmonotone proximal gradient methods with average-type line search achieve the global convergence of the whole sequence when the local (rather than global) Lipschitz continuity is assumed. However, these results have not been extended to nonmonotone proximal gradient methods with Grippo-type line search. In this manuscript, we also establish the global convergence of the entire sequence of Grippo-type proximal gradient methods and rate-of-convergence results under local Lipschitz continuity and the KL property, without requiring boundedness of the iterates. {Our analysis does not rely on any partition of the index set. Instead, it exploits a sufficient decrease of the max-type merit function over every $m+1$ iterations, where $m$ denotes the memory parameter of the line search. Numerical experiments on image restoration and dictionary learning illustrate the practical performance of Grippo-type proximal gradient methods in comparison with their monotone and ZH-type counterparts.}
\par\addvspace{\baselineskip}
}

{
\par\addvspace{\baselineskip}
}

{
\par\addvspace{\baselineskip}
}

\section{Introduction}\label{Sec:Intro}
\indent Let us consider the following optimization problem
\begin{equation}\label{Eq:P}\tag{Q}
	\min_x \ q(x):=f(x) + g(x) \qquad \text{s.t.} \quad x \in \mathbb X,
\end{equation}
where $\mathbb X$ is a Euclidean space, i.e., real and finite-dimensional Hilbert space, $f: \mathbb X \to \mathbb R$ is continuously differentiable, $g: \mathbb X \to \overline{\mathbb R}$ is assumed to be merely lower semicontinuous.  Note that \eqref{Eq:P} is nonconvex, which has a wide range of applications in practice, like in machine learning, image processing,  and data science \cite{BianChen2015,BrucksteinDonohoElad2009,BolteSabachTeboulleVaisbourd2018}.  \\
\indent A class of nonmonotone proximal gradient methods (NPG) has demonstrated strong performance in large-scale nonconvex optimization problems, such as sparse learning and compressed sensing. By allowing the objective to increase temporarily, they avoid conservative stepsizes imposed by the monotone scheme and consequently mitigate getting stuck in bad local structures. According to the nonmonotone techniques employed, existing popular NPG can be categorized into two classes: based on Grippo-type (max-rule) \cite{grippo1986nonmonotone} and ZH-type (average/mean-rule) line search \cite{doi:10.1137/S1052623403428208}.

 The convergence theory associated with (monotone and nonmonotone) proximal gradient methods primarily requires the derivative of the smooth part of the objective function ($\nabla f$) to be globally Lipschitz continuous.  However, the requirement is quite restrictive in practical scenarios.  Jia et al. in \cite[Examples~3.6 and~3.7]{jia2023convergence} presented two classical examples to illustrate that the global Lipschitz assumption on $\nabla f$ is typically violated, while the local Lipschitz condition is often satisfied.  Kanzow and Mehlitz in \cite{KanzowMehlitz2022} readdressed the classical monotone proximal gradient method \cite[Algorithm~3.1]{KanzowMehlitz2022} with local (not global any more) Lipschitz assumption of $\nabla f$ and Grippo-type NPG \cite[Algorithm~4.1]{KanzowMehlitz2022} under the condition that $q$ (or $g$) is continuous (or uniformly continuous on a sublevel set), and provided subsequential convergence results.  Regarding the convergence of the entire sequence generated by a proximal gradient method with the local Lipschitz assumption, \cite{jia2023convergence, bonettini2018block} provided fundamental analysis by employing the Kurdyka-{\L}ojasiewicz (KL) property of the objective function.  De Marchi in \cite{de2023proximal} considered an adaptive NPG method based on an averaged (ZH-type \cite{doi:10.1137/S1052623403428208}) line search and established subsequential convergence and global worst-case rates for the iterates under the local Lipschitz assumption of $\nabla f$. Qian et al. in \cite{qian2025convergence} proposed a general framework for the global convergence of ZH-type NPG methods under the KL property, however, their analysis requires the global Lipschitz continuity of $\nabla f$. Subsequently, Kanzow and Lehmann in \cite{kanzow2025convergence} obtained similar results only under local Lipschitz continuity of $\nabla f$.

 De Marchi \cite{de2023proximal} remarked that ``Although the max and averaging
nonmonotonicity flavors exhibit comparable capabilities, guarantees under weak assumptions are
currently available for the latter only.'' This observation motivated us to investigate the convergence of Grippo-type NPG under assumptions weaker than those employed in most existing works, including the global Lipschitz continuity of $\nabla f$ \cite{qian2025convergence}, the continuity of $q$ (or $g$) \cite{KanzowMehlitz2022}, and the convexity of $g$ \cite{wright2009sparse}. Compared with that of monotone proximal gradient methods (PG) and ZH-type NPG, the convergence analysis of Grippo-type NPG is more delicate, since the associated merit sequence is merely nonincreasing. This manuscript focuses on theoretical aspects of Grippo-type NPG within a general framework  under the assumptions of local Lipschitz smoothness as well as the KL property. Such a framework not only provides a clearer understanding of their convergence behavior but also facilitates a broad range of applications, such as in the context of multiplier penalty methods \cite{JiaKanzowMehlitzWachsmuth2021}.

This manuscript is organized as follows: We begin by reviewing the state of the art of NPG in \cref{Sec:Comparision} and then introduce some background knowledge in \cref{Sec: Pre}. Next, we review the classical Grippo-type NPG and discuss the traditional continuity assumptions in \cref{Sec:max}. The convergence analysis of the proposed algorithm, including the convergence rate, is presented in \cref{Sec:convergence}. Two numerical experiments are conducted in \Cref{Sec:Num}. Finally, \cref{Sec:con} concludes the manuscript.

\section{State of the art in the global convergence of NPG}\label{Sec:Comparision}
For both Grippo-type and ZH-type NPG, a candidate iterate $x^{k+1} \in \dom q$ is acceptable if the corresponding objective $q(x^{k+1})$ is less than a prescribed merit function, defined by
\begin{equation*}
\Phi_k:=(1-p)\Phi_{k-1}+pq(x^k) \ \text{(ZH-type)}, \quad q(x^{l(k)}):=\max_{j=0,\ldots, \min\{m, k\}} q(x^{k-j}) \ \text{(Grippo-type)},
\end{equation*}
where $p\in (0, 1]$ and $m\in \mathbb N$ are constants, $l(k)\in \{k-m, \ldots, k \}$. Note that both $p$ and $m$ control the level of nonmonotonicity.  For smaller $p$ or larger $m$, the corresponding merit function attains a larger value,  hence imposing a weaker condition for the acceptance of $x^{k+1}$ compared to the monotone proximal gradient methods \cite{de2023proximal}. The values of $p=1$ and $m=0$ lead to the monotone behavior, i.e., NPG degenerate into their corresponding monotone counterparts, see \cite[Algorithm~3.1]{KanzowMehlitz2022} and \cite[Algorithm~3.1]{jia2023convergence}. 

In practice, the nonmonotone line search strategies often enable the iterates generated by NPG to escape narrow curved valleys and traverse difficult regions more efficiently than those generated by PG. Therefore, NPG frequently exhibit superior numerical performance on some, particularly nonconvex, examples. However, this improved practical behavior comes at the price of a more challenging convergence analysis, since the functional sequence is no longer sufficiently monotone. As two popular nonmonotone schemes, Grippo-type and ZH-type NPG exhibit comparable capabilities \cite{de2023proximal}, but the convergence analysis of ZH-type NPG is considerably simpler because its associated merit sequence $\{\Phi_k\}$ is strictly decreasing. More precisely,
$$\Phi_{k+1} \leq \Phi_k-\frac{c_k}{2}\|x^{k+1}-x^k\|^2 \quad \forall k\in \mathbb N,$$
where $c_k>0$ depends on the iteration index and the algorithmic parameters.
In contrast, for Grippo-type NPG, the associated merit sequence $\{q(x^{l(k)})\}$ is merely nonincreasing, that is,
\begin{equation*}
    q(x^{l(k+1)}) \leq q(x^{l(k)}) \quad \forall k\in \mathbb N.
\end{equation*}
This weaker descent property of the merit sequence, together with the fact that the functional sequence is allowed to be nonmonotone, substantially complicates the convergence analysis of Grippo-type NPG.

Let us briefly review some existing subsequential convergence results discussed in \Cref{Sec:Intro}. Kanzow and Mehlitz in \cite{KanzowMehlitz2022} established the convergence results of Grippo-type NPG under the condition that $g$ is continuous. They also remarked in \cite[Section~4]{KanzowMehlitz2022} that ``the nonmonotone proximal gradient method also requires stronger assumptions in order to prove a suitable convergence result''. Later, De Marchi \cite{de2023proximal} proved the subsequential convergence of ZH-type NPG under the same assumptions commonly imposed for PG, namely either the continuity of $g$ or the local Lipschitz continuity of $\nabla f$, see also \cite[Theorem~3.1]{KanzowMehlitz2022}. De Marchi remarked in \cite{de2023proximal} that convergence guarantees under weak assumptions are currently available only for ZH-type NPG.

In this manuscript, we establish the subsequential convergence of Grippo-type NPG under the same assumptions required by ZH-type NPG in \cite{de2023proximal}. Specifically, both ZH-type and Grippo-type NPG admit subsequential convergence under the local Lipschitz continuity of $\nabla f$ or the continuity of $g$. Hence, the currently available results do not support the view that Grippo-type NPG requires more restrictive assumptions than either ZH-type NPG or PG. Instead, the challenge lies in the considerably more delicate convergence analysis required for Grippo-type NPG.

Recently, by leveraging the KL property, both  types of NPG achieve the global convergence along the whole sequence, not the subsequence any more. We next present detailed analysis of these results.

To date, a sufficient decrease of the functional sequence appears to be necessary for the technical proof when the KL property is employed \cite{AttouchBolteRedontSoubeyran2010,AttouchBolteSvaiter2013,BolteSabachTeboulle2014,BolteSabachTeboulleVaisbourd2018}. However, as mentioned above, NPG fail to generate a functional sequence exhibiting a sufficient decrease. To the best of our knowledge,  nearly all existing studies about the global convergence of NPG under the KL property rely on partitioning the index sets \cite{doi:10.1137/22M1469663, kanzow2025convergence, qian2025convergence}.  Specifically, these works divide the indices into two subsets: one subset ensures a sufficient decrease in the functional /merit sequence, while the complement accounts for the remaining case. For ZH-type NPG, Qian et al. in \cite{qian2025convergence} considered the following partition:
\begin{equation}\label{Eq:indexpartZH}
K_1:=\left\{k\in \mathbb N \,|\, q(x^k) \leq \Phi_{k+\bar m}\right\}, \quad K_2:=\left\{k\in \mathbb N \,|\, q(x^k) > \Phi_{k+\bar m}\right\},
\end{equation}
where $\bar m$ is a predetermined integer that relies on $p$ to facilitate the convergence analysis. The global convergence guarantee in \cite{qian2025convergence} relies heavily on the requirement that $\nabla f$ is globally Lipschitz continuous, which limits the broader application of NPG. Based on this work, Kanzow and Lehmann in \cite{kanzow2025convergence} adopted the same partition technique and achieved similar results merely under the local Lipschitz continuity of $\nabla f$. 

Note that the partition strategy \eqref{Eq:indexpartZH} is tailored to ZH-type NPG, where the merit sequence itself admits a quadratic decrease. For Grippo-type NPG, the partition strategy adopted in \cite{doi:10.1137/22M1469663} is given by 
\begin{equation*}
K:=\left\{k \in \mathbb N \,|\,  q(x^{l(k+1)})-q(x^{k+1}) > \frac{\mu}{2}\|x^{k+1}-x^k\|^2\right\}, \quad \overline K:=\mathbb N \setminus K,
\end{equation*}
where $\mu$ is a fixed constant. To guarantee the global convergence, it requires that
\begin{enumerate}
    \item \label{Item:dec}$\sum_{K\ni k=0} \sqrt{ q(x^{l(k+1)})-q(x^{k+1})}< \infty$, which holds when $q$ is weakly-convex around the accumulation point.
    \item \label{Item:relerror}The relative error condition is needed for all iterates.
    \item \label{Item:bound}The sublevel set is bounded.
\end{enumerate}
Note that \ref{Item:dec} depends on the asymptotic behaviour of the algorithm, which is generally difficult to verify, although the continuity of $g$ (or $q$) is obviously sufficient. Moreover, \ref{Item:relerror} does not hold under local Lipschitz continuity of $\nabla f$. In fact, \ref{Item:bound} was also considered in \cite{CohenHallakTeboulle2022} for the corresponding convergence analysis of PG. Since \ref{Item:bound} implies that the whole iterates remain in a bounded region, the assumption of local Lipschitz continuity effectively reduces to a global Lipschitz condition along the generated sequence. In this sense, the global Lipschitz framework is not completely avoided, but rather implicitly recovered through the boundedness of the iterates. In this manuscript, we do not impose  \ref{Item:bound} or any similar boundedness assumption. Instead, we construct a neighborhood centered at an accumulation point of the generated sequence. In this situation, only the corresponding convergent subsequence lies in this neighborhood, rather than the entire sequence as in \cite{CohenHallakTeboulle2022}. By exploiting the KL property, we further show that all sufficiently large iterates eventually enter and remain in this neighborhood.

In this manuscript, {we show that a partition of the index set is not necessary for Grippo-type NPG, and none of the assumptions \ref{Item:dec}–\ref{Item:bound} is required. The key observation is that the merit sequence $\{q(x^{l(k)})\}_{k\in \mathbb N}$ admits a sufficient decrease over every $m+1$ iterations, though it is merely nonincreasing from one iteration to the next; see \Cref{Prop:Cons}.} We then establish a general convergence framework along the entire sequence for Grippo-type NPG, provided that the KL property is satisfied and $\nabla f$ is locally Lipschitz continuous, as required by PG \cite[Assumption~3.1]{jia2023convergence} and ZH-type NPG \cite[Assumption~3.1]{kanzow2025convergence}. Moreover, the assumptions adopted in this manuscript are in fact slightly weaker, since we only require $g$ to be {prox-bounded with threshold $\gamma_g$ and $\gamma_{\min}>1/\gamma_g$}, whereas \cite{jia2023convergence,kanzow2025convergence} assume that $g$ is bounded from below by an affine function.

\section{Preliminaries}\label{Sec: Pre}
Throughout the paper, the Euclidean space $\mathbb X$ is equipped with the inner product 
$\langle\cdot,\cdot\rangle\colon \mathbb X\times\mathbb X\to\R$
and the associated norm $\norm{\cdot}$. 
Denote
\[
	\dist(x,A):=\inf\left\{\norm{y-x}\,|\,y\in A\right\}
\]
as the distance of the point $x$ to the set $A$ with
$\dist(x,\emptyset):=\infty$.
For any given $\varepsilon>0$,  denote $B_\varepsilon(x):=\{y\in\mathbb X\,|\,\norm{y-x}\leq\varepsilon\}$
as the closed $\varepsilon$-ball centered at $x$.

Let the function $f\colon\mathbb X\to\R$ be continuously differentiable, the continuous linear operator
$f'(x)\colon\mathbb X\to\R$ denotes its derivative
at $x\in\mathbb X$, and we use $\nabla f(x):=f'(x)^*1$ where $f'(x)^*\colon\R\to\mathbb X$ 
is the adjoint of $f'(x)$.
So, $\nabla f$ is a mapping from $\mathbb X$ to $\mathbb X$.

A sequence $ \{ x^k \} \subset \mathbb X $ is said to
converge \emph{Q-linearly} to $ x^*\in\mathbb X $ if there is a constant
$ c \in (0,1) $ such that the inequality
\[
   \| x^{k+1} - x^* \| \leq c \| x^k - x^* \|
\]
holds for all sufficiently large $ k \in \N $. Furthermore,
$\{x^k\}$ converges \emph{R-linearly} to $ x^* $ if and only if we
have
\[
   \limsup_{k \to \infty} \| x^k - x^* \|^{1/k} < 1.
\]
Note that the R-linear convergence holds if there 
exist constants $ a > 0 $ and $ b \in (0,1) $ such that
$ \| x^k - x^* \| \leq a b^k $ holds for all sufficiently
large $ k\in\N $, in other words, $ \| x^k - x^* \| $ is 
dominated by a Q-linearly convergent null sequence.

Let a function $q\colon\mathbb X\to\overline\R$ be merely lower semicontinuous
and let $x\in\dom q$ where $\dom q:=\{x\in\mathbb X\,|\,q(x)<\infty\}$
denotes the domain of $q$. Then
\[
	\widehat\partial q(x)
	:=
	\left\{
		\eta\in\mathbb X\,\middle|\,
		\liminf\limits_{y\to x,\,y\neq x}
		\frac{q(y)-q(x)-\langle \eta,y-x\rangle}{\norm{y-x}}\geq 0
	\right\}
\] 
is called the {\em regular} (or {\em Fr\'{e}chet}) {\em subdifferential} of $q$ at $x$.
Furthermore, 
\[
	\partial q(x)
	:=
	\left\{
		\eta\in\mathbb X\,\middle|\,
		\begin{aligned}
		&\exists\{x^k\},\{\eta^k\}\subset\mathbb X\colon\\
		&\qquad
		x^k\to x,\, q(x^k)\to q(x),\,\eta^k\to\eta,\,
		\eta^k\in\widehat{\partial}q(x^k)\,\forall k\in\N
		\end{aligned}
	\right\}
\]
is denoted as the {\em limiting} (or {\em Mordukhovich}) 
{\em subdifferential} of $q$ at $x$.
Naturally, $\widehat{\partial}q(x)\subset\partial q(x)$ always holds.
Whenever $q$ is convex,  both subdifferentials coincide, i.e.,
\[
	\widehat{\partial}q(x)
	=
	\partial q(x)
	=
	\{
		\eta\in\mathbb X\,|\,
		\forall y\in\dom q \colon\,q(y)\geq q(x)+\langle\eta,y-x\rangle
	\}.
\]
By Fermat's rule \cite[Proposition~1.30(i)]{Mordukhovich2018},
whenever $x^*\in\dom q$ is a local minimizer
of $q$, then $0\in\widehat\partial q(x^*)$ holds, consequently $ 0 \in \partial q(x^*) $ holds as well.

Since $f$ is continuously differentiable, then for any fixed $x\in\dom g$, the sum rule
\begin{equation}\label{eq:sum_rule}
		\partial (f+g)(x)
		=
		\nabla f(x)+ \partial g(x)
\end{equation}
holds,  see \cite[Proposition~1.30(ii)]{Mordukhovich2018}.
Fermat's rule shows that the optimality
condition
\begin{equation*}
	0 \in \nabla f (x^*)+ \partial g(x^*)
\end{equation*}
holds at any local minimizer $ x^*\in\dom g $ of \eqref{Eq:P}. Any point $ x^* \in \dom g $ satisfying
this necessary optimality condition is called an 
\emph{M(Mordukhovich)-stationary point} of \eqref{Eq:P}.

The \textit{proximal} mapping of $q: \mathbb X \to \overline{\mathbb R}$ with stepsize $\gamma>0$ is defined by
\begin{equation*}
    \text{prox}_{\gamma q}(x):=\text{argmin}_{z\in \mathbb X} \ q(z)+\frac{1}{2\gamma}\|z-x\|^2.
\end{equation*}
$q$ is \textit{prox-bounded} if it is proper and $q+\frac{1}{2\gamma}\|\cdot\|^2$ is bounded from below on $\mathbb X$ with some $\gamma>0$. When $q$ is lower semicontinuous, for any $\gamma\in (0, \gamma_q)$, $\text{prox}_{\gamma q}$ is locally bounded, nonempty, and compact-valued \cite[Theorem~1.25]{RockafellarWets2009}, where $\gamma_q$ is the supremum of all $\gamma$ such that $q$ is prox-bounded.

We next introduce the Kurdyka--{\L}ojasiewicz (KL) property which plays a 
vital role in this manuscript. The 
definition stated below is a generalization of the classical 
KL inequality for nonsmooth functions as
introduced in
\cite{AttouchBolteRedontSoubeyran2010,BolteDaniilidisLewis2007,BolteDaniilidisLewisShiota2007}
and afterwards used in the convergence analysis of many
nonsmooth optimization algorithms, see
\cite{attouch2009convergence,AttouchBolteSvaiter2013,BolteSabachTeboulle2014,BotCsetnek2016,BotCsetnekLaszlo2016,Ochs2018,OchsChenBroxPock2014}
for a couple of examples.

\begin{definition}\label{Def:KL-property}
Let $ g\colon \mathbb X \to \overline{\R} $ be 
lower semicontinuous. We say that $ g $ has the 
\emph{KL property}
at $ x^* \in \{ x \in \mathbb X \,|\, \partial g(x)\neq\emptyset \} $ if there exist a constant 
$ \eta > 0 $, a neighborhood $ U\subset\mathbb X $ of $ x^* $, and a continuous
concave function $ \chi\colon[0, \eta] \to [0,\infty) $ 
which is continuously differentiable on $(0,\eta)$ and satisfies $\chi(0)=0$ as well as
$\chi'(t)>0$ for all $t\in(0,\eta)$
such that the so-called \emph{KL inequality}
\[
   \chi ' \big( g(x) - g(x^*) \big) \dist \big( 0, \partial 
   g(x) \big) \geq 1
\]
holds for all $ x \in U \cap \big\{ x \in \mathbb X \,|\, 
g(x^*) < g(x) < g(x^*) + \eta \big\} $.
The function $ \chi $ is denoted as the \emph{desingularization function}.
\end{definition}

A popular example of the desingularization function is
given by $ \chi (t) := c t^{\theta} $ for 
$ \theta \in (0,1] $ and some constant $ c > 0 $, where the
parameter $ \theta $ is called the \emph{KL exponent},
see \cite{BolteDaniilidisLewisShiota2007,Kurdyka1998}.

\section{Grippo-type nonmonotone proximal gradient methods}\label{Sec:max}
This section focuses on a class of the Grippo-type nonmonotone proximal gradient method, where the line search is chosen as the max-type rule.  Let us now introduce the algorithm which is derived from \cite[Algorithm~4.1]{KanzowMehlitz2022}, {where $\gamma_g\in (0, \infty]$ denotes the supremum of all $\gamma>0$ such that $g+\frac{1}{2\gamma}\|\cdot\|^2$ is bounded from below on $\mathbb X$.}
\begin{algorithm}\caption{A Grippo-type nonmonotone proximal gradient method}
	\label{Alg:maxNonMonotoneProxGrad}
	\begin{algorithmic}[1]
		\REQUIRE $\tau > 1$, {${1}/{\gamma_g} < \gamma_{\min} \leq  \gamma_{\max} < \infty$ (with $1/\infty:=0$)}, $m \in \mathbb N$,
			$\delta \in (0,1)$, $x^0 \in \dom q$.
		\STATE Set $k := 0$.
		\WHILE{A suitable termination criterion is violated at iteration $ k $}
		\STATE Set $m_k:=\min\{k, m\}$ and choose $ \gamma_k^0 \in [ \gamma_{\min}, \gamma_{\max}] $.
		\STATE\label{step:subproblem_solve_maxMonotoneProxGrad} 
			For $ i = 0, 1, 2, \ldots $, compute a solution $ x^{k,i} $ of
      		\begin{equation}\label{Eq:maxNonSubki}
         		\min_x \ f (x^k) + \langle\nabla f(x^k), x - x^k \rangle + \frac{\gamma_{k,i}}{2} \| x - x^k \|^2 + g (x), 
         		\quad x \in \mathbb X
      		\end{equation}
      		with $ \gamma_{k,i} := \tau^i \gamma_k^0 $, until the acceptance criterion
      		\begin{equation}\label{Eq:maxNonStepCrit}
         		q(x^{k,i}) \leq 
         		\max_{j=0,1,\ldots, m_k}  q(x^{k-j})- \delta \frac{\gamma_{k,i}}{2} \| x^{k,i} - x^k \|^2 
      		\end{equation}
      		holds.
		\STATE \label{item':remark} Denote by $ i_k := i $ the terminal value, and set $ \gamma_k := 
      			\gamma_{k,i_k} $ and $ x^{k+1} := x^{k,i_k} $.
      	\STATE Set $ k \leftarrow k + 1 $.
		\ENDWHILE
		\RETURN $x^k$
	\end{algorithmic}
\end{algorithm}

Throughout this section, let us define $l(k)\in \{k-m_k, \ldots, k \}$ as an index satisfying
\begin{equation}\label{Eq:indexql}
q(x^{l(k)})= \max_{j=0,1, \ldots, m_k} q(x^{k-j})
\end{equation}
for each $k\in \mathbb N$.  
We introduce the following requirements.
\begin{assumption}\label{Ass:ProxGradNonMonotone}
\leavevmode
\begin{enumerate}[(a)]
   \item \label{itemnon:psi_bounded} The function $ q $ is bounded from below on $ \dom g $.
   \item \label{itemnon:phi_bounded_affine} The function  $ g$ is prox-bounded.
   \item \label{itemnon:local_Lipschitz} The function
   $ \nabla f\colon \mathbb X \to \mathbb X $ is locally Lipschitz continuous.
\end{enumerate}
\end{assumption}
\Cref{Ass:ProxGradNonMonotone} \ref{itemnon:psi_bounded} and \ref{itemnon:phi_bounded_affine} are standard assumptions for NPG where $\nabla f$ is locally Lipschitz continuous. Specifically, \ref{itemnon:psi_bounded} guarantees that the optimal value of \eqref{Eq:P} is finite, and \ref{itemnon:phi_bounded_affine}, together with $\gamma_{\min} > 1/\gamma_g$, indicates that the subproblems \eqref{Eq:maxNonSubki} admit solutions, and hence the algorithm is well-defined. Note that, as an alternative to \ref{itemnon:phi_bounded_affine}, several works such as \cite{KanzowMehlitz2022, jia2023convergence, kanzow2025convergence} assume that $g$ is bounded from below by an affine function in order to ensure the solvability of the subproblems of proximal gradient methods. However, this requirement is more restrictive than \ref{itemnon:phi_bounded_affine}.

Furthermore, in the context of Grippo-type line search methods, continuity of $g$ on $\dom g$ is typically assumed to establish convergence, as required in \cite{KanzowMehlitz2022,wright2009sparse,hager2011gradient}. Note that $g$ in \eqref {Eq:P} plays a central role in promoting sparser solutions. However, such a requirement on continuity heavily limits the application of NPG; for instance, it rules out problems involving the $\ell_0$-quasi-norm. Later, some assumptions concerning the asymptotic behavior of the generated sequences are introduced to establish convergence of Grippo-type proximal gradient methods. More specifically,
$$\liminf_{k\to \infty} q(x^k) \geq \liminf_{k\to \infty} q(x^{l(k)})$$ in \cite[(2.1)]{doi:10.1137/22M1469663} and 
$$ \limsup_{j \to \infty} q(x^{l(k_j)}) \leq q \left(\lim_{j \to \infty} x^{l(k_j)}\right)$$ for any convergent subsequence $\{x^{k_j}\}$  in \cite[H2]{qian2025gll}. These conditions are weaker than the continuity of $g$ (or $q$), but are still rather difficult to verify in practice. 

Note that these conditions are imposed to ensure $\|x^{k+1}-x^k\| \to 0$. In this manuscript, we observed that the continuity of $g$ is, in fact, not necessary for the corresponding convergence. More precisely, under \Cref{Ass:ProxGradNonMonotone}, where neither continuity nor convexity is required, we still have $\lim_{k\to \infty, x^k\in C}\|x^{k+1}-x^k\| = 0$ for any bounded set $C\subset \mathbb X$, which is sufficient for our analysis; see \Cref{Pro:maxprevious} \ref{item:maxconvergence of sequence}.

 
We first illustrate that \cref{Alg:maxNonMonotoneProxGrad} is well-defined, i.e., the inner loop in Step \ref{step:subproblem_solve_maxMonotoneProxGrad} terminates after finitely many steps.
\begin{lemma}\label{Lem:Well-def}
  Let \cref{Ass:ProxGradNonMonotone} \ref{itemnon:phi_bounded_affine} and \ref{itemnon:local_Lipschitz} hold. Consider a fixed $k$-iteration of \Cref{Alg:maxNonMonotoneProxGrad}, then the inner loop in Step  \ref{step:subproblem_solve_maxMonotoneProxGrad} is finite. 
\end{lemma}
\begin{proof}
Suppose, for the sake of contradiction, that the inner loop of \Cref{Alg:maxNonMonotoneProxGrad} does not terminate in finitely many iterations. Let us assume that $x^{k,i}$ is a solution of \eqref{Eq:maxNonSubki}, i.e., $x^{k,i}\in \text{prox}_{\frac{1}{\gamma_{k,i}} g}\big(x^k-\frac{1}{\gamma_{k,i}}\nabla f(x^k)\big) $. {Since $\frac{1}{\gamma_{k,i}}\leq \frac{1}{\gamma_{\min}}<\gamma_g$}, then $\{x^{k,i}\}$ is locally bounded by \cite[Theorem~1.25]{RockafellarWets2009}. Recall that $\nabla f$ is locally Lipschitz continuous, for any fixed $\beta\in (0,1)$, 
\begin{equation}\label{Eq:LocLip}
    f(x^{k,i}) \leq f(x^k)+\left< \nabla f(x^k), x^{k,i}-x^k\right>+\beta\frac{\gamma_{k,i}}{2}\|x^{k,i}-x^k\|^2
\end{equation}
holds after a finite number of backtracking steps, i.e., at most when $\gamma_{k,i}\geq \frac{L_k}{\beta}$ where $L_k>0$ is the Lipschitz constant of $\nabla f$ around $x^k$.
Recall that  $x^{k,i}$ is a solution of \eqref{Eq:maxNonSubki}, one has
\begin{equation}\label{Eq:min}
    f(x^k)+\left<\nabla f(x^k), x^{k,i}-x^k \right>+\frac{\gamma_{k,i}}{2}\|x^{k,i}-x^k\|^2+ g(x^{k,i}) \leq f(x^k)+g(x^k).
\end{equation}
Adding \eqref{Eq:LocLip} and \eqref{Eq:min} yields that
\begin{equation*}
\begin{aligned}
    q(x^{k,i}) & \leq q(x^k)-(1-\beta)\frac{\gamma_{k,i}}{2}\|x^{k,i}-x^k\|^2 \\
    & \leq \max_{j=0,1, \ldots, m_k} q(x^{k-j})-(1-\beta)\frac{\gamma_{k,i}}{2}\|x^{k,i}-x^k\|^2,
    \end{aligned}
\end{equation*}
which contradicts our assumption upon choosing $\delta=1-\beta$.
\end{proof}
\begin{proposition}\label{Pro:maxprevious}
Let \cref{Ass:ProxGradNonMonotone} hold and $\{x^k\}_{k\in \mathbb N}$ be any sequence generated by \Cref{Alg:maxNonMonotoneProxGrad},  then
\begin{enumerate}[(a)]
\item \label{item:maxdecreasingPhi} the sequence $\{q(x^{l(k)})\}_{k\in \mathbb N}$ is monotonically decreasing,
\item\label{Item:maxlevel set of q} the sequences $\{x^k\}_{k\in \mathbb N}$, $\{x^{l(k)}\}_{k\in \mathbb N}$ $\subset {\mathcal L_q(x^0):=\{x\in \mathbb X \,|\, q(x) \leq q(x^0)\}} \subset \dom g$,
\item \label{item:maxconvergence of sequence} $\lim_{k \to \infty, {x^k \in C}} \|x^{k+1}-x^k \| =0$ {for any bounded set $C \subset \mathbb X$}. 
\end{enumerate}
\end{proposition}
\begin{proof}
   Under \cref{Lem:Well-def}, the proofs of \ref{item:maxdecreasingPhi} and \ref{Item:maxlevel set of q} follow the same arguments as \cite[Lemma~4.1, Corollary~4.1]{KanzowMehlitz2022}, respectively, and are therefore omitted. It remains to prove \ref{item:maxconvergence of sequence}.
    
By \ref{item:maxdecreasingPhi}, one has
\begin{equation*}
    \lim_{k\to \infty}q(x^{l(k)}) = q^*
\end{equation*}
for some finite $q^* \in \mathbb R$. Moreover, \eqref{Eq:maxNonStepCrit} implies that
\begin{equation}\label{Eq:decreasing q(l(k)-s)}
    q(x^{l(k)-s}) \leq q(x^{l(l(k)-s-1)})-\delta \frac{\gamma_{l(k)-s-1}}{2}\left\|x^{l(k)-s}-x^{l(k)-s-1}\right\|^2 \quad \forall s \geq 0, k\geq m+s+1.
\end{equation}
Consequently,
\begin{equation}\label{Eq:outerlimit q(x^{l(k)})}
\limsup_{k\to \infty} q(x^{l(k)-s}) \leq \lim_{k\to \infty} q(x^{l(l(k)-s-1)})= q^* \quad \forall s \geq 0.
\end{equation}
On the other hand, \eqref{Eq:maxNonSubki}, 
together with the fact that $\gamma_k \geq \gamma_{\min}>0$ for all $k\in \mathbb N$, implies that
\begin{equation}\label{Eq:subp_g}
    \left< \nabla f(x^k), x^{k+1}-x^k \right>+\frac{\gamma_{\min}}{2}\|x^{k+1}-x^k\|^2 + g(x^{k+1}) \leq g(x^k) \quad \forall k\in \mathbb N.
\end{equation}

Setting $s=0$ in \eqref{Eq:decreasing q(l(k)-s)}, we obtain
\begin{equation*}
q(x^{l(k)}) \leq q(x^{l(l(k)-1)})-\delta \frac{\gamma_{l(k)-1}}{2}\|x^{l(k)}-x^{l(k)-1}\|^2 \quad \forall k\geq m+1.
\end{equation*}
Since $\gamma_{l(k)-1} \geq \gamma_{\min}>0$ for all $k\in \mathbb N$, we have
\begin{equation}\label{Eq:convx^{l(k)-1}}
    \lim_{k \to \infty} \|x^{l(k)}-x^{l(k)-1}\| =0.
\end{equation}
{By \eqref{Eq:maxNonStepCrit} and \Cref{Ass:ProxGradNonMonotone} \ref{itemnon:psi_bounded}, $\|x^{k+1}-x^k\|$ is uniformly bounded for all $k\in \mathbb N$. Let $C$ be an arbitrary bounded set. For those $k\in \mathbb N$ satisfying $x^k \in C$, we know that $x^{l(k)}, x^{l(k)-1}$ stay in a common ball, which is independent of $k$. }Then, in view of \Cref{Ass:ProxGradNonMonotone} \ref{itemnon:local_Lipschitz}, there exists a constant $L_1>0$ such that
\begin{equation}\label{Eq:Lip_f_l(k)}
    f(x^{l(k)-1}) \geq f(x^{l(k)}) + \left< \nabla f(x^{l(k)-1}), x^{l(k)-1}-x^{l(k)} \right> -\frac{L_{1}}{2} \| x^{l(k)-1}- x^{l(k)} \|^2
\end{equation}
for all sufficiently large $k\in \mathbb N$ with $x^k\in C$. Furthermore, by \eqref{Eq:subp_g}, we have
\begin{equation}\label{Eq:g_l(k)}
   g(x^{l(k)-1}) \geq g(x^{l(k)})+ \left< \nabla f(x^{l(k)-1}), x^{l(k)}-x^{l(k)-1} \right> + \frac{\gamma_{\min}}{2} \|x^{l(k)-1}-x^{l(k)}\|^2 
\end{equation}
for all $k \geq m+1$.
Adding \eqref{Eq:Lip_f_l(k)} and \eqref{Eq:g_l(k)} gives
\begin{equation*}
q(x^{l(k)-1}) \geq q(x^{l(k)})+ \frac{\gamma_{\min}-L_1}{2} \| x^{l(k)-1}- x^{l(k)} \|^2
\end{equation*}
for all sufficiently large $k\in \mathbb N$ {with $x^k\in C$}. {For those $x^k\in C$, }combining this with \eqref{Eq:convx^{l(k)-1}}, we have
\begin{equation*}
   \liminf_{k \to \infty} q(x^{l(k)-1}) \geq \lim_{k \to \infty}q(x^{l(k)}) = q^*.
\end{equation*}
Together with \eqref{Eq:outerlimit q(x^{l(k)})} with $s=1$, we have
\begin{equation*}
    \lim_{k \to \infty} q(x^{l(k)-1}) = q^*.
\end{equation*}

{Let $C\subset \mathbb X$ be an arbitrary bounded set}. We next prove, by induction, {for all $x^k\in C$},
\begin{equation}\label{Eq:convergence_alls}
    \lim_{k \to \infty} \|x^{l(k)-j+1}- x^{l(k)-j}\| = 0, \quad \lim_{k \to \infty} q(x^{l(k)-j})=q^* \quad \forall j \geq 1, j\in \mathbb N.
\end{equation}
The case $j=1$ has already been established above. Now suppose that \eqref{Eq:convergence_alls} holds for some integer $j > 1$, namely
\begin{equation}\label{Eq:limits_j}
    \lim_{k \to \infty} \|x^{l(k)-j+1}- x^{l(k)-j}\| = 0, \quad \lim_{k \to \infty} q(x^{l(k)-j})=q^*,
\end{equation}
we need to prove that \eqref{Eq:convergence_alls} also holds for $j+1$. Setting $s=j$ in \eqref{Eq:decreasing q(l(k)-s)}, we have
\begin{equation*}
    \| x^{l(k)-j} - x^{l(k)-(j+1)}\|^2 \leq \frac{2}{\delta \gamma_{\min}} \left( q(x^{l(l(k)-j-1)}) - q(x^{l(k)-j}) \right).
\end{equation*}
By \eqref{Eq:limits_j} (induction hypothesis), we have
\begin{equation}\label{Eq:limit1_j}
    \lim_{k \to \infty}\| x^{l(k)-j} - x^{l(k)-(j+1)}\|=0.
\end{equation}
This proves the first assertion in \eqref{Eq:convergence_alls} for $j+1$. 
Moreover, by \eqref{Eq:subp_g}, we have
\begin{equation}\label{Eq:addition1}
\begin{aligned}
    g(x^{l(k)-(j+1)}) & \geq g(x^{l(k)-j})+\left<\nabla f(x^{l(k)-(j+1)}), x^{l(k)-j} -  x^{l(k)-(j+1)}\right>\\
    &~~~~+\frac{\gamma_{\min}}{2} \|x^{l(k)-j} -  x^{l(k)-(j+1)}\|^2.
    \end{aligned}
\end{equation}
{On the other hand, by \eqref{Eq:limit1_j} and the same reasoning as for $L_1$, there exists
a constant $L_2>0$ such that}
\begin{equation}\label{Eq:addition2}
\begin{aligned}
    f(x^{l(k)-(j+1)}) & \geq f(x^{l(k)-j})+ \left< \nabla f(x^{l(k)-j-1}), x^{l(k)-(j+1)} - x^{l(k)-j} \right>\\
    &~~~~-\frac{L_2}{2} \|x^{l(k)-(j+1)} - x^{l(k)-j}\|^2
    \end{aligned}
\end{equation}
for sufficiently large $k\in \mathbb N$ {with $x^k\in C$}. Adding \eqref{Eq:addition1} and \eqref{Eq:addition2} implies
\begin{equation*}
    q(x^{l(k)-(j+1)}) \geq q(x^{l(k)-j})+\frac{\gamma_{\min}-L_2}{2} \|x^{l(k)-(j+1)} - x^{l(k)-j}\|^2
\end{equation*}
for sufficiently large $k\in \mathbb N$ {with $x^k\in C$}. 
Using \eqref{Eq:limits_j} (induction hypothesis), together with \eqref{Eq:limit1_j}, we have
\begin{equation*}
    \liminf_{k \to \infty} q(x^{l(k)-(j+1)}) \geq \lim_{k \to \infty} q(x^{l(k)-j}) = q^*.
\end{equation*}
Combining this with \eqref{Eq:outerlimit q(x^{l(k)})}, we conclude that
\begin{equation*}
\lim_{k \to \infty} q(x^{l(k)-(j+1)}) =q^*. 
\end{equation*}
Therefore, \eqref{Eq:convergence_alls} holds for $j+1$, which completes the induction. 

{Let $x^k\in C$. By \eqref{Eq:maxNonStepCrit} and \Cref{Ass:ProxGradNonMonotone} \ref{itemnon:psi_bounded}, we know that $x^{k+m+1}$ belongs to a bounded set $C'$, which is independent of $k$. Then, \eqref{Eq:convergence_alls}, with
$C'$ and $k+m+1$ in place of $C$ and $k$, implies
\begin{equation*}
    \lim_{k \to \infty, x^k\in C} \|x^{l(k+m+1)-j+1}-x^{l(k+m+1)-j}\| =0 \quad \forall j \geq 1, j\in \mathbb N.
\end{equation*}
Taking $j=l(k+m+1)-k$ yields that $\lim_{k\to \infty, x^k\in C} \|x^{k+1}-x^k\| =0$.}
\end{proof}

{Note that the stronger assertion $\lim_{k\to \infty} \|x^{k+1}-x^k\|=0$ along the whole
sequence was established in \cite[Proposition~4.1]{KanzowMehlitz2022}, under the assumption that
$q$ is uniformly continuous on $\mathcal L_{q}(x^0)$, without requiring the (local) Lipschitz continuity of $\nabla f$. In contrast, \Cref{Pro:maxprevious}
\ref{item:maxconvergence of sequence} relies on the local Lipschitz continuity of $\nabla f$, while dispensing with continuity (and related weaker assumptions) on $q$ (or $g$). If, in addition,
$\mathcal L_q(x^0)$ is bounded, the assertion along the whole sequence can also be established. Since the local version in \Cref{Pro:maxprevious} \ref{item:maxconvergence of sequence} is
sufficient for the subsequent analysis, we do not impose such an additional assumption.} In both cases, the convergence analysis of Grippo-type NPG relies on an induction argument. Such a technique, however, is unnecessary for ZH-type NPG because the corresponding merit sequence is strictly decreasing; see \cite[Lemma~4.3]{de2023proximal}.

The following result establishes that the sequence $\{\gamma_k\}_{k\in \mathbb N}$ is locally bounded. The proof is motivated by \cite[Lemma~4.1]{jia2023convergence}.
\begin{lemma}\label{Lem:maxboundedgamma}
Let \cref{Ass:ProxGradNonMonotone} hold, $\{x^k\}_{k\in \mathbb N}$ be any sequence generated by \Cref{Alg:maxNonMonotoneProxGrad}, and $\bar x$ be an accumulation point of $\{x^k\}_{k\in \mathbb N}$. Then, for any $\rho>0$, there is a constant $\bar \gamma_\rho>0$ (depending on $\rho$) such that $\gamma_k \leq \bar \gamma_\rho$ for all $k\in \mathbb N$ such that $x^k \in B_\rho(\bar x)$.
\end{lemma}
\begin{proof}
For any fixed $\rho>0$, in view of \cref{Ass:ProxGradNonMonotone} \ref{itemnon:local_Lipschitz}, let us denote $L_{2\rho}$ as the Lipschitz constant of $\nabla f$ on $B_{2\rho}(\bar x)$.
    By contradiction, we assume that there is an index set $\K \subset \mathbb N$ satisfying $x^k\in B_{\rho}(\bar x)$ for all $k\in \K$ such that $\{\gamma_k\}_{k\in \K}$ is unbounded. Without loss of generality, we may assume that $\gamma_k \to_{\K} \infty$, that the sequence $\{x^k\}_{k\in \K}$ converges to some point $\hat x$ (not necessarily equal to $\bar x$). For each $k\in \K$, $\hat \gamma_k:=\gamma_k/\tau =\tau^{i_k-1}\gamma_k^0\to \infty$, the corresponding trial vector $\hat x^k:=x^{k, i_k-1}$ does not satisfy the termination criterion \eqref{Eq:maxNonStepCrit}, that is,
    \begin{equation}\label{Eq:Nostop}
        q(\hat x^k) > q(x^{l(k)})-\delta \frac{\hat \gamma_k}{2}\|\hat x^k-x^k\|^2 \geq q(x^k)-\delta \frac{\hat \gamma_k}{2}\|\hat x^k-x^k\|^2.
    \end{equation}
    Consequently, $\hat x^k \neq x^k$ for each $k\in \K$.
    
{Since $\hat x^k$ is a solution of \eqref{Eq:maxNonSubki}, $\{\hat x^k\}_{k\in \mathcal K}$ is bounded by the analysis in \Cref{Lem:Well-def}. Furthermore, by $\hat \gamma_k \to_{\mathcal K} \infty$, we have $\|\hat x^k-x^k\| \to_{\mathcal K} 0$.} Thus, for all sufficiently large $k\in \mathcal K$, one has $\|\hat x^k-\bar x\| \leq 2 \rho$ and consequently
    \begin{equation}\label{Eq:Lipineq}
        f(\hat x^k) \leq f(x^k)+\left<\nabla f(x^k),\hat x^k-x^k\right>+\frac{L_{2\rho}}{2}\|\hat x^k-x^k\|^2
    \end{equation}
    by the local Lipschitz continuity of $\nabla f$.
    Combining \eqref{Eq:Nostop} and \eqref{Eq:Lipineq}, we obtain    
    \begin{equation*}
    \begin{aligned}
       -\delta \frac{\hat \gamma_k}{2}\|\hat x^k-x^k\|^2 & \leq q(\hat x^k) -q(x^k)=f(\hat x^k)+g(\hat x^k)-f(x^k)-g(x^k)\\
       & \leq \left<\nabla f(x^k),\hat x^k-x^k\right>+\frac{L_{2\rho}}{2}\|\hat x^k-x^k\|^2+g(\hat x^k)-g(x^k)\\
       & \leq \frac{L_{2\rho}}{2}\|\hat x^k-x^k\|^2-\frac{\hat \gamma_k}{2}\|\hat x^k-x^k\|^2,
    \end{aligned}
    \end{equation*}
    where the last inequality follows from the fact that $\hat x^k$ is a solution of \eqref{Eq:maxNonSubki}. This implies $$(1-\delta)\frac{\hat \gamma_k}{2}\|\hat x^k-x^k\|^2 \leq \frac{L_{2\rho}}{2}\|\hat x^k-x^k\|^2$$ for all sufficiently large $k\in \K$. Recall that $\hat x^k \neq x^k$ for all $k \in \K$, then $(1-\delta)\hat \gamma_k \leq L_{2\rho}$ for all sufficiently large $k\in \K$, which contradicts our assumption that $\{\gamma_k\}_{k\in \K}$ is unbounded.
\end{proof}
Patterning the proof above, the stepsize sequence is also bounded along convergent subsequences. 
\begin{corollary}\label{Cor:StepsizeSubsBound}
    Let \cref{Ass:ProxGradNonMonotone} hold and $ \{ x^k \}_{k\in \mathbb N} $
be any sequence generated by \Cref{Alg:maxNonMonotoneProxGrad}.
Suppose that $ \{ x^k \}_{k\in \K} $ is a subsequence converging to
some limit point $ \bar x $, then $\{\gamma_k\}_{k\in \K}$ is bounded.
\end{corollary}

Consequently, we obtain the following property for $q$.
\begin{lemma}\label{Lem:gcontinuity-like}
    Let \cref{Ass:ProxGradNonMonotone} hold, $\{x^k\}_{k\in \mathbb N}$ be any sequence generated by \Cref{Alg:maxNonMonotoneProxGrad}, and $\bar x$ be an accumulation point of $\{x^k\}_{k\in \mathbb N}$. Suppose that $\mathcal K \subset \mathbb N$ is the index set satisfying $x^k \to_{\K} \bar x$, then one has $q(x^{k+1}) \to_\K q(\bar x)$.
\end{lemma}
\begin{proof}
    By $x^k\to_{\K} \bar x$ and $\|x^{k+1}-x^k\|\to_{\mathcal K} 0$ (cf. \Cref{Pro:maxprevious}\ \ref{item:maxconvergence of sequence}), one has $x^{k+1} \to_{\K} \bar x$. Since $g$ and consequently $q$ is lower semicontinuous, then one has
\begin{equation*}
    q(\bar x) \leq \liminf_{k\in \K} q(x^{k+1}) \leq \limsup_{k\in \K} q(x^{k+1}).
\end{equation*}
On the other hand, since $x^{k+1}$ is a solution of \eqref{Eq:maxNonSubki}, one has
\begin{equation*}
    \left<\nabla f(x^k), x^{k+1}-x^k\right>+\frac{\gamma_k}{2}\|x^{k+1}-x^k\|^2+g(x^{k+1}) \leq \left<\nabla f(x^k), \bar x-x^k\right>+\frac{\gamma_k}{2}\|x^k-\bar x\|^2+g(\bar x)
\end{equation*}
for all $k\in \mathbb N$. Let us recall that $\nabla f$ is locally Lipschitz continuous, $\{\gamma_k\}_{k\in \K}$ is bounded in view of \Cref{Cor:StepsizeSubsBound}, $\|x^{k+1}-x^k\|\to_{\mathcal K} 0$, and $x^k \to_{\K} \bar x$, then one has
\begin{equation*}
    \limsup_{k\in \K} g(x^{k+1}) \leq g(\bar x).
\end{equation*}
Therefore, $ \lim_{k\in \K} q(x^{k+1}) = q(\bar x).$
\end{proof}

Let us next establish the subsequential convergence of \Cref{Alg:maxNonMonotoneProxGrad}.
   \begin{theorem}\label{Th:Conv_subs}
         Let \cref{Ass:ProxGradNonMonotone} hold, $\{x^k\}_{k\in \mathbb N}$ be any sequence generated by \Cref{Alg:maxNonMonotoneProxGrad}, and $\bar x$ be an accumulation point of $\{x^k\}_{k\in \mathbb N}$. Then $\bar x$ is M-stationary for \eqref{Eq:P}.
    \end{theorem}
    \begin{proof}
     Without loss of generality, let $\mathcal K \subset \mathbb N$ be an index set such that $x^k \to_{\K} \bar x$, and consequently $x^{k+1} \to_\K \bar x$. By \Cref{Pro:maxprevious}\ \ref{item:maxconvergence of sequence} and \Cref{Cor:StepsizeSubsBound}, we have
        \begin{equation}\label{Eq:gammanorm0}
            \lim_{k\in \K} \gamma_k \|x^{k+1}-x^k\| =0.
        \end{equation}
        Let us recall that $x^{k+1}$ is a solution of the subproblem \eqref{Eq:maxNonSubki}, the first-order optimality condition implies that
        \begin{equation*}
        0\in \nabla f(x^k)+\gamma_k(x^{k+1}-x^k)+\partial g(x^{k+1}) \quad k\in \mathbb N,
        \end{equation*}
        it follows that
        \begin{equation*}
            0 \in \partial q(x^{k+1})+\nabla f(x^k)-\nabla f(x^{k+1})+\gamma_k(x^{k+1}-x^k) \quad \forall k\in \mathbb N.
        \end{equation*}
        By the continuity of $\nabla f$, \Cref{Pro:maxprevious}\ \ref{item:maxconvergence of sequence}, \eqref{Eq:gammanorm0}, and \Cref{Lem:gcontinuity-like}, we have
        \begin{equation*}
            0\in \partial q(\bar x),
        \end{equation*}
        i.e., $\bar x$ is an M-stationary point for \eqref{Eq:P}.
    \end{proof}

Note that we have established the subsequential convergence of Grippo-type NPG merely under \Cref{Ass:ProxGradNonMonotone}. Notably, this assumption neither requires the continuity or convexity of $g$ (including any of their common alternatives), nor the global Lipschitz continuity of $\nabla f$. It is worth emphasizing that \cite[Theorem~4.6]{de2023proximal} employed exactly the same assumption, \Cref{Ass:ProxGradNonMonotone}, to establish the subsequential convergence of the ZH-type NPG. Therefore, both ZH-type and Grippo-type NPG methods admit subsequential convergence guarantees under \Cref{Ass:ProxGradNonMonotone}.

\section{Convergence analysis}\label{Sec:convergence}
We now discuss the convergence properties of the sequence generated by \Cref{Alg:maxNonMonotoneProxGrad} in the presence of the KL property of $q$ at the mentioned accumulation point $\bar x$. To this end, we first present the following result, which shows that the merit sequence $\{q(x^{l(k)})\}_{k\in \mathbb N}$ admits a sufficient decrease over every $m+1$ iterations.
\begin{proposition}\label{Prop:Cons}
Let \cref{Ass:ProxGradNonMonotone} hold and $ \{ x^k \}_{k\in \mathbb N} $
be any sequence generated by \Cref{Alg:maxNonMonotoneProxGrad}. { Then, for any bounded set $C\subset \mathbb X$, there exists a constant $c>0$ such that
\begin{equation*}
\left\|x^{k+1}-x^{k}\right\| \leq c\sqrt{q(x^{l(k)})- q(x^{l(k+m+1)})}
\end{equation*}
holds for all sufficiently large $k\in \mathbb N$ with $x^k\in C$.}
\end{proposition}
\begin{proof}
{By \eqref{Eq:maxNonStepCrit} and \Cref{Pro:maxprevious} \ref{item:maxdecreasingPhi}, we have
\begin{equation}\label{Eq:Up_bound_dif_traj}
    \|x^{i+1}-x^i\|^2 \leq {\frac{2}{\delta \gamma_{\min}}\big( q(x^{l(k)})-q(x^{i+1})\big)} \quad \forall i\geq k.
\end{equation}
If $l(k+m+1)=k+1$, taking $c=\sqrt{2/(\delta \gamma_{\min})}$ directly yields the assertion. It remains to consider the case $l(k+m+1)\neq k+1$.}

 {By \Cref{Pro:maxprevious} \ref{item:maxconvergence of sequence}, for all sufficiently large $k\in \mathbb N$ with $x^k\in C$, we know that $x^k, x^{k+1}, \ldots, x^{k+m+1}$ belong to a common ball, which is independent of $k$. Let $L_3>0$ be the Lipschitz constant of $\nabla f$ on this ball. Then, for all $k\leq i\leq k+m$, we have
\begin{equation*}
    f(x^i) \geq f(x^{i+1}) + \left< \nabla f(x^i),x^i-x^{i+1} \right> - \frac{L_3}{2} \|x^{i+1}-x^i\|^2. 
\end{equation*}
Moreover, \eqref{Eq:maxNonSubki} implies
\begin{equation*}
    g(x^i) \geq \left< \nabla f(x^i),x^{i+1}-x^{i} \right> + \frac{\gamma_i}{2} \|x^{i+1}-x^i\|^2+g(x^{i+1}).
\end{equation*}
Thus, we have
\begin{equation}\label{Eq:dif_q}
    q(x^i) \geq q(x^{i+1})-\frac{L_3}{2} \|x^{i+1}-x^i\|^2 \quad \forall k \leq i\leq k+m.
\end{equation}
Combining \eqref{Eq:Up_bound_dif_traj} and \eqref{Eq:dif_q} implies
\begin{equation*}
    \left( 1+\frac{L_3}{\delta \gamma_{\min}}\right) \big( q(x^{l(k)}) - q(x^{i+1})\big) \geq q(x^{l(k)})-q(x^i) \quad \forall k \leq i \leq k+m.
\end{equation*}
Thus, we have
\begin{equation*}
\begin{aligned}
    q(x^{l(k)})-q(x^{k+1}) &\leq \left( 1+\frac{L_3}{\delta \gamma_{\min}}\right) \big( q(x^{l(k)})- q(x^{k+2})\big)\leq \ldots\\
    & \leq \left( 1+\frac{L_3}{\delta \gamma_{\min}}\right)^{l(k+m+1)-(k+1)} \big( q(x^{l(k)})- q(x^{l(k+m+1)})\big)\\
    & \leq \left( 1+\frac{L_3}{\delta \gamma_{\min}}\right)^m \big( q(x^{l(k)})- q(x^{l(k+m+1)})\big).
    \end{aligned}
\end{equation*}
Using \eqref{Eq:maxNonStepCrit} again, we obtain
\begin{equation*}
    \|x^{k+1}-x^k\|^2 \leq \frac{2}{\delta \gamma_{\min}}\left( 1+\frac{L_3}{\delta \gamma_{\min}}\right)^m \big( q(x^{l(k)})- q(x^{l(k+m+1)})\big)
\end{equation*}
for all sufficiently large $k\in \mathbb N$ with $x^k\in C$. Then, taking $c:= \sqrt{\frac{2}{\delta \gamma_{\min}}\left( 1+\frac{L_3}{\delta \gamma_{\min}}\right)^m} $ yields the assertion.}
\end{proof}

{As in \Cref{Sec:max}, we now fix an accumulation point $\bar x$ of $\{x^k\}_{k\in \mathbb N}$ and a subsequence $\{x^k\}_{k\in \mathcal K}$ converging to $\bar x$. This section focuses on the convergence of the whole sequence, provided that $q$ has the KL property at $\bar x$. To this end, let $U$, $\eta$, and $\chi$ be the corresponding neighborhood, constant, and desingularization function. We may assume that 
$\eta>0$ is a sufficiently small constant such that 
\begin{equation*}
   (m+1)\eta < \frac{1}{2}, \quad  B_{(m+1)\eta}(\bar x) \subset U.
\end{equation*}
By \Cref{Pro:maxprevious} \ref{item:maxconvergence of sequence} with $C:=B_2(\bar x)$, let $\hat k \in \mathbb N$ be sufficiently large such that
\begin{equation}\label{Eq:maxeta}
\sup_{k \geq \hat k, x^k\in B_2(\bar x)} \|x^{k+1}-x^k\| \leq \eta.
\end{equation}
Moreover, without loss of generality, \Cref{Prop:Cons} is valid for all $k \geq \hat k$ with $x^k\in B_2(\bar x)$. We therefore denote $c_{\hat k}>0$ as a constant satisfying
\begin{equation}\label{Eq:ck}
    \|x^{k+1}-x^{k}\| \leq c_{\hat k} \sqrt{q(x^{l(k)})-q(x^{l(k+m+1)})} \quad \forall k \geq \hat k \ \text{with}\ x^k\in B_2(\bar x).
\end{equation}}
Define
\begin{equation}\label{Eq:maxrho}
\rho:=(m+1)\eta+\frac{1}{2},
\end{equation}
as well as the compact set 
\begin{equation}\label{Eq:maxC_rho}
C_{\rho}:=B_{2\rho}(\bar x) \cap \mathcal L_q(x^0).
\end{equation}
Consequently, let $L_{\rho}>0$ be the (global) Lipschitz constant of $\nabla f$ on $C_{\rho}$ from \eqref{Eq:maxC_rho}. In view of \cref{Lem:maxboundedgamma}, let $\bar \gamma_{\rho}>0$ satisfy
\begin{equation}\label{Eq:maxgamma_rho}
\gamma_k \leq \bar \gamma_{\rho} \quad \forall x^k\in C_{\rho}.
\end{equation} 
Thanks to the above notation, 
we can identify a new neighborhood centered at the accumulation point, with a very small radius, which is primarily used to ensure the convergence of the whole sequence under the assumption of the KL property of $q$.  We now introduce such radius.  
\begin{lemma}\label{LemNon:maxalpha-small}
Let \cref{Ass:ProxGradNonMonotone} hold and $ \{ x^k \}_{k\in \mathbb N} $
be any sequence generated by \Cref{Alg:maxNonMonotoneProxGrad}.
Suppose that $ \{ x^k \}_{k\in \K} $ is a subsequence converging to
some limit point $ \bar x $, and that $ q $ has the KL property
at $\bar x$ with desingularization function $ \chi $. Then there is a sufficiently large constant $ k_0 \in \mathbb N $
{with $k_0-m-1\in \mathcal K$ sufficiently large }such that the corresponding constant defined by
{\begin{equation}\label{EqNon:maxalpha}
\begin{aligned}
   \alpha &:= 
   \| x^{k_0} - \bar x \|
{+ (m+1)\left(\frac{\tau_1}{3}+\tau_2\right)}\chi\big(q(x^{l(k_0)})-q(\bar x)\big)+c_{\hat k}\sqrt{q(x^{l(k_0)})-q(\bar x)}\\
    &~~~~+\frac{m+1}{3}\sqrt{\frac{2\big(q(x^{l(k_0-m-1)})-q(\bar x)\big)}{\delta\gamma_{\min}}},
\end{aligned}
\end{equation}
with $\tau_1:=\frac{2(\bar\gamma_\rho+L_\rho)}{\delta\gamma_{\min}}$ and ${\tau_2:=c_{\hat k}^2(\bar\gamma_\rho+L_\rho)}$
satisfies $ \alpha < \eta$}, where $\rho>0$, $\bar\gamma_\rho>0$, and $c_{\hat k}$ are
the constants defined in \eqref{Eq:maxrho}, \eqref{Eq:maxgamma_rho}, and \eqref{Eq:ck}, respectively,
while 
$ \delta>0 $ and $ \gamma_{\min}>0 $ are the parameters from
\Cref{Alg:maxNonMonotoneProxGrad}.
\end{lemma}
\begin{proof}
{From the fact that $x^k \to_{\K} \bar x$ and \Cref{Pro:maxprevious} \ref{item:maxconvergence of sequence}, we have $x^{k+j}\to_{\K}\bar x$ for all $0\leq j\leq m+1$. Hence, $\|x^{k_0}-\bar x\|$ is sufficiently small by $k_0-m-1\in\K$. Moreover, since $k\leq l(k+m+1)-1\leq k+m$, we have $x^{l(k+m+1)-1}\to_{\K}\bar x$, and \Cref{Lem:gcontinuity-like} yields $q(x^{l(k+m+1)})\to_{\K} q(\bar x)$. It follows from \Cref{Pro:maxprevious} \ref{item:maxdecreasingPhi} that $q(x^{l(k)})\to q(\bar x)$. Thus, both $q(x^{l(k_0)})-q(\bar x)$ and $q(x^{l(k_0-m-1)})-q(\bar x)$ are sufficiently small, and so is $\chi\big(q(x^{l(k_0)})-q(\bar x)\big)$ by the continuity of $\chi$ and $\chi(0)=0$. Since $\eta$ and all the other constants in \eqref{EqNon:maxalpha} are independent of $k_0$, we have $\alpha<\eta$.}
\end{proof}

Similarly to the analysis of \cite[Lemma~4.4]{jia2023convergence}, we obtain the following result.
\begin{lemma}\label{LemNon:maxDistanceSubgrad}
Let \cref{Ass:ProxGradNonMonotone} hold, and $ \{ x^k \}_{k\in \mathbb N} $
be any sequence generated by \Cref{Alg:maxNonMonotoneProxGrad}.
Suppose that $ \{ x^k \}_{k \in \K} $ is a subsequence converging to
some limit point $ \bar x $, 
then
\begin{equation*}
	\dist\big( 0, \partial q (x^{k+1}) \big) \leq 
	\big( \bar \gamma_{\rho} + L_{\rho} \big) \| x^{k+1} - 
	x^k \|
\end{equation*}
holds for all sufficiently large 
$ k\geq \hat k$ such that $ x^k \in B_{\rho} (\bar x) $,
where $ \rho $ denotes the constant from  \eqref{Eq:maxrho},
$ \bar \gamma_{\rho}>0$ is the constant from \eqref{Eq:maxgamma_rho},
and $L_{\rho}>0$ is the Lipschitz constant of $\nabla f$ on $C_\rho$
from \eqref{Eq:maxC_rho}.
\end{lemma}
By employing the KL property,  we next illustrate that the subsequential trajectory has a finite length.
\begin{theorem}\label{Thmnon:maxauxConv}
Let \cref{Ass:ProxGradNonMonotone} hold and $ \{ x^k \}_{k\in \mathbb N} $
be any sequence generated by \Cref{Alg:maxNonMonotoneProxGrad}.
Suppose that $ \{ x^k \}_{k\in \K} $ is a subsequence converging to
some limit point $ \bar x $, and that $ q $ has the KL property
at $\bar x$.  If $q(x^{l(k)}) \neq q(\bar x)$ for all $k \in \mathbb N$  and for any $v \geq k_0$ where $k_0$ is used to define $\alpha$ in \cref{LemNon:maxalpha-small},  if $x^k\in B_{\alpha}(\bar x)$ holds for all $k_0 \leq k \leq v$, then we have
\begin{equation*}
\sum_{k=k_0}^{v} \left\|x^{l(k)}-x^{l(k)-1}\right\| \leq \frac{4{(m+1)}}{3}\left( \sqrt{\frac{2\big(q(x^{l(k_0-m-1)})-q(\bar x)\big)}{\delta \gamma_{\min}}}+{\tau_1}\chi\big(q(x^{l(k_0)})-q(\bar x)\big) \right).
\end{equation*}
\end{theorem}
\begin{proof}

Without loss of generality,  we also assume that $k_0 \geq \hat k+m+1$ (defined by \eqref{Eq:maxeta}) and $k_0$ is sufficiently large to satisfy
\begin{equation*}
q(x^{l(k_0)})<q(\bar x)+\eta,
\end{equation*}
and then 
\begin{equation}\label{Eq:maxk0}
q(\bar x)<q(x^{l(k)})\leq q(x^{l(k_0)})<q(\bar x)+\eta \quad \forall k \geq k_0.
\end{equation}
Let $\chi: [0,\eta] \to [0, \infty)$ be the desingularization function from the KL property of $q$. Due to $\chi(0)=0$ and $\chi'(t)>0$ for all $t\in (0,\eta)$, one obtains
\begin{equation*}
\chi\big(q(x^{l(k)})-q(\bar x)\big) \geq 0 \quad \forall k \geq k_0.
\end{equation*}

{Since $k_0-m-1\in\mathcal K$ is sufficiently large, we have $x^{k_0-m-1},\ldots,x^{k_0}\in B_2(\bar x)$, so that \eqref{Eq:maxeta} can be used for these indices.} 
For any $v \geq k_0$,  if $x^k \in B_{\alpha}(\bar x)$ holds for all $ k_0 \leq k \leq v$, one has $x^{l(k)} \in {B_{\alpha+m\eta}(\bar x)\subset U}$ for all $k_0 \leq  k \leq v$ from \eqref{Eq:maxeta},
then the
KL property of $q$ at $\bar x$ yields that
\begin{equation*}
\chi'\big(q(x^{l(k)})-q(\bar x)\big)\dist\big(0, \partial q(x^{l(k)})\big) \geq 1 \quad \forall k_0 \leq k \leq v,
\end{equation*}
and it follows from the concavity of $\chi$ that
\begin{equation}\label{Eq:KLineq}
\chi\big(q(x^{l(k)})-q(\bar x)\big)-\chi\big(q(x^{l(k+m+1)})-q(\bar x)\big) \geq \frac{q(x^{l(k)})-q(x^{l(k+m+1)})}{\dist(0, \partial q(x^{l(k)}))} \quad \forall  k_0 \leq k \leq v.
\end{equation}
By \eqref{Eq:maxNonStepCrit}, we have
\begin{equation}\label{Eq:preplusKL}
\begin{aligned}
\delta\frac{\gamma_{\min}}{2}\left\|x^{l(k+m+1)}-x^{l(k+m+1)-1}\right\|^2 &\leq q(x^{l(l(k+m+1)-1)})-q(x^{l(k+m+1)}) \\
&\leq q(x^{l(k)})-q(x^{l(k+m+1)}) \quad \forall k\in \mathbb N.
\end{aligned}
\end{equation}
Since $\|x^{l(k)-1}-\bar x\| \leq \|x^{l(k)-1}-x^{l(k)}\|+\|x^{l(k)}-\bar x\|\leq \alpha+(m+1)\eta<\rho$ for all $k_0 \leq k \leq v$ by \eqref{Eq:maxeta}, \cref{LemNon:maxDistanceSubgrad} implies
\begin{equation*}
\dist \big(0, \partial q(x^{l(k)}) \big) \leq (\bar \gamma_{\rho}+L_{\rho})\|x^{l(k)}-x^{l(k)-1}\|.
\end{equation*}
Then \eqref{Eq:KLineq} and \eqref{Eq:preplusKL}  imply that
\begin{equation}
\chi\big(q(x^{l(k)})-q(\bar x)\big)-\chi\big(q(x^{l(k+m+1)})-q(\bar x)\big) \geq \frac{\delta\frac{\gamma_{\min}}{2}\|x^{l(k+m+1)}-x^{l(k+m+1)-1}\|^2}{(\bar \gamma_{\rho}+L_{\rho})\|x^{l(k)}-x^{l(k)-1}\|}
\end{equation}
holds for all  $k_0 \leq k \leq v$ satisfying $x^k \in B_{\alpha}(\bar x)$.
Employing the inequality $\sqrt{ab} \leq \frac{1}{4} a+b$ for any $a \geq 0$ and $b \geq 0$, we have
\begin{equation*}
\begin{aligned}
&\left\|x^{l(k+m+1)}-x^{l(k+m+1)-1}\right\| \\
&\leq \sqrt{{\tau_1}\left\|x^{l(k)}-x^{l(k)-1}\right\|\big(\chi\big(q(x^{l(k)})-q(\bar x)\big)-\chi\big(q(x^{l(k+m+1)})-q(\bar x)\big) \big)}\\
& \leq \frac{1}{4}\left\|x^{l(k)}-x^{l(k)-1}\right\|+{\tau_1}\big(\chi\big(q(x^{l(k)})-q(\bar x)\big)-\chi\big(q(x^{l(k+m+1)})-q(\bar x)\big) \big)
\end{aligned}
\end{equation*}
for all $k_0 \leq k \leq v$ satisfying $x^k \in B_{\alpha}(\bar x)$.
Then,  summation yields
\begin{equation*}
\begin{aligned}
&\sum_{k=k_0+m+1}^{v+m+1} \left\|x^{l(k)}-x^{l(k)-1}\right\|=\sum_{k=k_0}^v \left\|x^{l(k+m+1)}-x^{l(k+m+1)-1}\right\| \\
&\leq \frac{1}{4}\sum_{k=k_0}^v\left\|x^{l(k)}-x^{l(k)-1}\right\|+{\tau_1}\sum_{k=k_0}^v \left(\chi\big(q(x^{l(k)})-q(\bar x)\big)-\chi\big(q(x^{l(k+m+1)})-q(\bar x)\big)\right)\\
& \leq  \frac{1}{4}\sum_{k=k_0}^v\left\|x^{l(k)}-x^{l(k)-1}\right\|+{\tau_1}\sum_{k=k_0}^{k_0+m} \chi\big(q(x^{l(k)})-q(\bar x)\big),
\end{aligned}
\end{equation*}
consequently,
\begin{equation*}
\frac{3}{4}\sum_{k=k_0+m+1}^{v+m+1} \left\|x^{l(k)}-x^{l(k)-1}\right\| \leq \frac{1}{4}\sum_{k=k_0}^{k_0+m}\left\|x^{l(k)}-x^{l(k)-1}\right\|+{\tau_1}\sum_{k=k_0}^{k_0+m} \chi\big(q(x^{l(k)})-q(\bar x)\big),
\end{equation*}
which implies from \eqref{Eq:maxNonStepCrit} and \cref{Pro:maxprevious} \ref{item:maxdecreasingPhi} that
\begin{equation*}
\begin{aligned}
&\frac{3}{4}\sum_{k=k_0}^{v+m+1} \left\|x^{l(k)}-x^{l(k)-1}\right\|\\
&~~~~\leq \sum_{k=k_0}^{k_0+m}\left\|x^{l(k)}-x^{l(k)-1}\right\|+{\tau_1}\sum_{k=k_0}^{k_0+m} \chi\big(q(x^{l(k)})-q(\bar x)\big)\\
&~~~~ \leq \sum_{k=k_0}^{k_0+m} \sqrt{\frac{2\big(q(x^{l(l(k)-1)})-q(x^{l(k)})\big)}{\delta \gamma_{\min}}}+{\tau_1}\sum_{k=k_0}^{k_0+m} \chi\big(q(x^{l(k)})-q(\bar x)\big)\\
&~~~~ \leq {(m+1)}\left(\sqrt{\frac{2\big(q(x^{l(k_0-m-1)})-q(x^{l(k_0+m)})\big)}{\delta \gamma_{\min}}}+{\tau_1}\chi\big(q(x^{l(k_0)})-q(\bar x)\big)\right).
\end{aligned}
\end{equation*}
Hence, by \eqref{Eq:maxk0}, we have
\begin{equation*}
\begin{aligned}
&\sum_{k=k_0}^{v}\|x^{l(k)}-x^{l(k)-1}\| \\
&\leq \frac{4{(m+1)}}{3}\left( \sqrt{\frac{2\big(q(x^{l(k_0-m-1)})-q(x^{l(k_0+m)})\big)}{\delta \gamma_{\min}}}+{\tau_1}\chi\big(q(x^{l(k_0)})-q(\bar x)\big) \right)\\
&\leq \frac{4{(m+1)}}{3}\left( \sqrt{\frac{2\big(q(x^{l(k_0-m-1)})-q(\bar x)\big)}{\delta \gamma_{\min}}}+{\tau_1}\chi\big(q(x^{l(k_0)})-q(\bar x)\big) \right).
\end{aligned}
\end{equation*}
\end{proof}
\begin{theorem}\label{Thmnon:maxGlobConv}
Let \cref{Ass:ProxGradNonMonotone}
 hold and $ \{ x^k \}_{k\in \mathbb N} $
be any sequence generated by \Cref{Alg:maxNonMonotoneProxGrad}.
Suppose that $ \{ x^k \}_{k\in \K} $ is a subsequence converging to
some limit point $ \bar x $, and that $ q $ has the KL property
at $\bar x$, then the entire sequence $ \{ x^k \}_{k\in \mathbb N} $ converges
to $ \bar x$ and consequently $\{q(x^{k+1})\}_{k\in \mathbb N}$ converges to $q (\bar x)$.
\end{theorem}
\begin{proof}
By \cref{Pro:maxprevious}~\ref{item:maxdecreasingPhi}, one knows that the whole sequence $\{q(x^{l(k)})\}_{k\in \mathbb N}$ is monotonically decreasing. Moreover, from the proof of \Cref{LemNon:maxalpha-small}, we have $q(x^{l(k)}) \to_{\K} q(\bar x)$. Hence, $q(x^{l(k)}) \to q(\bar x)$, and consequently, $q(x^{l(k)}) \geq q(\bar x)$ for all $k\in \mathbb N$. If $q(x^{l(\bar k)})=q(\bar x)$ holds for some index $\bar k\in \mathbb N$, which, by monotonicity, implies that $q(x^{l(\bar k+1)})=q(\bar x)$, then we claim that $x^{k+1}=x^k$ for all $k \geq \bar k+m_{\bar k}$ ($m_{\bar k}=m$ if $\bar k$ is sufficiently large) by \cite[Lemma~3.2~(iv)]{doi:10.1137/22M1469663}.
Since the subsequence $\{x^k\}_{k\in \K}$ is assumed to converge to $\bar x$, this implies that $x^k=\bar x$ for all $k \in \mathbb N$ sufficiently large.  Then the entire (eventually constant) sequence $\{x^k\}_{k\in \mathbb N}$ is convergent to $\bar x$ in this situation.\\
\indent It remains to consider the case where $q(x^{l(k)})>q(\bar x)$ for all $k\in \mathbb N$.  Recall the analysis in \cref{Thmnon:maxauxConv}, let us assume again that $k_0 \geq \hat k+m+1$
  \ and $k_0-m-1\in \mathcal K$ is sufficiently large to satisfy
\begin{equation}\label{Eq:Tmaxk0}
q(x^{l(k_0)})<q(\bar x)+\eta.
\end{equation}
We now claim that the following two statements hold for all $k\geq k_0$:
\begin{enumerate}[(a)]
	\item \label{Itemnon:maxInd-1}
	   $ x^k \in B_{\alpha} (\bar x) $, 
	\item \label{Itemnon:maxInd-2}
	  $ \| x^{k_0} - \bar x \| + \sum_{i=k_0}^k \| x^{i+1} - x^i \| \leq \alpha $, which is equivalent to
	  \begin{equation}\label{Eqnon:maxInd-2}
\begin{aligned}
	  	& \sum_{i=k_0}^k \| x^{i+1} - x^i \| \\
&{ \leq (m+1)\left(\frac{\tau_1}{3}+\tau_2\right)}\chi\big(q(x^{l(k_0)})-q(\bar x)\big)+c_{\hat k}\sqrt{q(x^{l(k_0)})-q(\bar x)}\\
    &~~~~+\frac{m+1}{3}\sqrt{\frac{2\big(q(x^{l(k_0-m-1)})-q(\bar x)\big)}{\delta\gamma_{\min}}},
\end{aligned}
	  \end{equation}
\end{enumerate}
where $\alpha$ is defined in \eqref{EqNon:maxalpha}.
We still verify these two statements jointly by induction. For $k=k_0$, statement \ref{Itemnon:maxInd-1} holds by the definition of $\alpha$ in \eqref{EqNon:maxalpha}. {Thus, \Cref{LemNon:maxalpha-small} and \eqref{Eq:ck} imply that
\begin{equation*}
    \|x^{k_0+1}-x^{k_0}\| \leq c_{\hat k} \sqrt{q(x^{l(k_0)})-q(x^{l(k_0+m+1)})} \leq c_{\hat k} \sqrt{q(x^{l(k_0)})-q(\bar x)},
\end{equation*}
then \eqref{Eqnon:maxInd-2} holds.}
Suppose that both statements are valid for some $k\geq k_0$. Using the triangle inequality, the induction hypothesis, and the definition of $\alpha$, we have
\begin{equation*}
\|x^{k+1}-\bar x \| \leq \sum_{i=k_0}^{k}\|x^{i+1}-x^i\|+\|x^{k_0}-\bar x\|\leq \alpha,
\end{equation*}
i.e., statement \ref{Itemnon:maxInd-1} holds for $k+1$ in place of $k$.  Therefore, we have $x^i \in B_{\alpha}(\bar x)$ for all $k_0 \leq i \leq k+1$ by induction. The verification of the induction step for \eqref{Eqnon:maxInd-2} is more involved.  

{Define
\begin{equation*}
    \Delta_{i,j}:=\chi\big(q(x^{l(i)})-q(\bar x)\big)-\chi\big(q(x^{l(j)})-q(\bar x)\big)
\end{equation*}
for short. For all $k_0\leq i\leq k+1$, it follows from \Cref{LemNon:maxalpha-small} that $x^i\in B_2(\bar x)$. Thus, we have
\begin{equation}\label{Eq:onestep}
\begin{aligned}
    \|x^{i+1}-x^i\| &\leq c_{\hat k}\sqrt{q(x^{l(i)})-q(x^{l(i+m+1)})}\\
    &\leq \sqrt{c_{\hat k}^2(\bar\gamma_\rho+L_\rho)\Delta_{i,i+m+1}\|x^{l(i)}-x^{l(i)-1}\|}\\
    &\leq \frac14\|x^{l(i)}-x^{l(i)-1}\|+c^2_{\hat k}(\bar\gamma_\rho+L_\rho)\Delta_{i,i+m+1},
\end{aligned}
\end{equation}
where the second inequality is from \eqref{Eq:KLineq} and \Cref{LemNon:maxDistanceSubgrad}, and the last inequality follows from the fact that $\sqrt{ab}\leq\frac14a+b$ for any $a\geq0$ and $b\geq0$. 
Since $\chi\big(q(x^{l(i)})-q(\bar x)\big)$ is nonnegative and nonincreasing in $i$, we have
\begin{equation*}
\begin{aligned}
\sum_{i=k_0}^{k+1}\Delta_{i,i+m+1}&=\sum_{i=k_0}^{k+1}\chi \big(q(x^{l(i)})-q(\bar x)\big) - \sum_{i=k_0}^{k+1}\chi \big(q(x^{l(i+m+1)})-q(\bar x)\big)\\
& = \sum_{i=k_0}^{k+1}\chi \big(q(x^{l(i)})-q(\bar x)\big) - \sum_{i=k_0+m+1}^{k+m+2}\chi \big(q(x^{l(i)})-q(\bar x)\big)\\
 &   \leq\sum_{i=k_0}^{k_0+m}\chi\big(q(x^{l(i)})-q(\bar x)\big)\leq(m+1)\chi\big(q(x^{l(k_0)})-q(\bar x)\big).
    \end{aligned}
\end{equation*}
It, together with \eqref{Eq:onestep} and \Cref{Thmnon:maxauxConv}, implies
\begin{equation*}
\begin{aligned}
    \sum_{i=k_0}^{k+1}\|x^{i+1}-x^i\|
    &\leq \frac{m+1}{3}\sqrt{\frac{2\big(q(x^{l(k_0-m-1)})-q(\bar x)\big)}{\delta\gamma_{\min}}}\\
    &~~~~+(m+1)\left(\frac{\tau_1}{3}+\tau_2\right)\chi\big(q(x^{l(k_0)})-q(\bar x)\big).
\end{aligned}
\end{equation*}
Hence, statement (b) holds for $k+1$, and this completes the induction.}

In particular, it follows from \ref{Itemnon:maxInd-1} that $x^k\in B_{\alpha}(\bar x)$ for all $k \geq k_0$. Taking $k \to \infty$ in \eqref{Eqnon:maxInd-2} therefore shows that $\{x^k\}_{k\in \mathbb N}$ is a Cauchy sequence and, thus, convergent. Since we already know that $\bar x$ is an accumulation point, it follows that the entire sequence $\{x^k\}_{k\in \mathbb N}$ is convergent to $\bar x$. Taking an argument similar to that in \Cref{Lem:gcontinuity-like}, we obtain $q(x^{k+1}) \to q(\bar x)$.
\end{proof}
Note that if $m=0$, then we have $q(x^k)\geq q(x^{k+1})$ for all $k\in \mathbb N$, i.e., $\{q(x^k)\}_{k\in \mathbb N}$ is decreasing, then \Cref{Alg:maxNonMonotoneProxGrad} degenerates into \cite[Algorithm~3.1]{jia2023convergence}, where the convergence and convergence rate of the whole sequence were established. 
In the following,  we illustrate the convergence rate of \Cref{Alg:maxNonMonotoneProxGrad} for general $m$.
\begin{theorem}\label{Thm:maxRate-of-Conv}
Let \cref{Ass:ProxGradNonMonotone} hold and $ \{ x^k \}_{k\in \mathbb N} $
be any sequence generated by \Cref{Alg:maxNonMonotoneProxGrad}.
Suppose that $ \{ x^k \}_{k\in \K} $ is a subsequence converging to
some limit point $ \bar x $, and that $ q $ has the KL property
at $ \bar x $. Then the entire sequence $ \{ x^k \}_{k\in \mathbb N} $ converges
to $ \bar x $, and if the corresponding desingularization function
has the form $ \chi (t) = c t^{\theta} $ for some $ c > 0 $ and $\theta \in (0,1]$, then
the following statements hold:
\begin{enumerate}[(i)]
          \item \label{conv rate equal 1} if $\theta=1$, then the sequences $\{q(x^{l(k)})\}_{k\in \mathbb N}$ and $\{x^k\}_{k\in \mathbb N}$ converge in a finite number of steps to $q(\bar x)$ and $\bar x$, respectively.
         \item \label{conv rate les 0.5} if $\theta\in [\frac{1}{2}, 1)$,  then the sequence $\{q(x^{l(k)})\}_{k\in \mathbb N}$ converges R-linearly to $q(\bar x)$, and the sequence $\{x^k\}_{k\in \mathbb N}$ converges R-linearly to $\bar x$.
        \item \label{conv rate more 0.5} if $\theta\in (0, \frac{1}{2})$, then there exist some positive constants $\eta_1$ and $\eta_2$ such that
           \begin{align*}
           q(x^{l(k)})-q(\bar x) &\leq  \eta_1 k^{-\frac{1}{1-2\theta}}\\
          \|x^k-\bar x\| &\leq  \eta_2 k^{-\frac{\theta}{1-2\theta}}
             \end{align*}
           for sufficiently large $k$.
\end{enumerate}
\end{theorem}
\begin{proof}
Without loss of generality, we assume that $q(x^{l(k)})>q(\bar x)$ for all $k\in \mathbb N$. Therefore, for all $k \geq k_0$ which is defined by \cref{LemNon:maxalpha-small}, \eqref{Eq:maxk0} holds, and then the KL property of $q$ at $\bar x$ and \cref{LemNon:maxDistanceSubgrad} imply that
\begin{equation}\label{Eq:KLlast}
\begin{aligned}
1 &\leq \chi'\big(q(x^{l(k)})-q(\bar x)\big) \dist\big(0,\partial q(x^{l(k)})\big)\\
& \leq c\theta \big(q(x^{l(k)})-q(\bar x)\big)^{\theta-1}(\bar \gamma_{\rho}+L_{\rho})\|x^{l(k)}-x^{l(k)-1}\| \quad \forall k\geq k_0.
\end{aligned}
\end{equation}
\eqref{Eq:preplusKL} and \eqref{Eq:KLlast} imply that
\begin{equation*}
\begin{aligned}
q(x^{l(k+m+1)})-q(x^{l(k)})&\leq -\delta \frac{\gamma_{\min}}{2}\|x^{l(k+m+1)}-x^{l(k+m+1)-1}\|^2\\
& \leq -\delta \frac{\gamma_{\min}}{2(c\theta)^2(\bar \gamma_{\rho}+L_{\rho})^2}\big(q(x^{l(k+m+1)})-q(\bar x)\big)^{2(1-\theta)}\\
& =-\xi\big(q(x^{l(k+m+1)})-q(\bar x)\big)^{2(1-\theta)} \quad \forall k\geq k_0
\end{aligned}
\end{equation*}
with $\xi:=\delta \frac{\gamma_{\min}}{2(c\theta)^2(\bar \gamma_{\rho}+L_{\rho})^2}$. Hence, we have
\begin{equation}\label{Eq:Relq}
\big(q(x^{l(k+m+1)})-q(\bar x)\big)^{2(1-\theta)} \leq \frac{1}{\xi}\big(q(x^{l(k)})-q(x^{l(k+m+1)})\big) \quad \forall k\geq k_0.
\end{equation}
{
Note that $0<q(x^{l(k)})-q(\bar x)<1$ for all $k\geq k_0$. We first consider the sequence $\{q(x^{l(k)})\}_{k\in\mathbb N}$.
\begin{itemize}
\item $\theta=1$: \eqref{Eq:Relq} implies that $q(x^{l(k)})-q(x^{l(k+m+1)})\geq\xi>0$ for all $k\geq k_0$, which contradicts $q(x^{l(k)})\to q(\bar x)$. Hence, $q(x^{l(k)})=q(\bar x)$ holds for some $k\in\mathbb N$, i.e., $\{q(x^{l(k)})\}_{k\in\mathbb N}$ converges to $q(\bar x)$ in a finite number of steps.

\item $\theta\in[\frac12,1)$: then we have $0<2(1-\theta)\leq1$. \eqref{Eq:Relq} implies that
\begin{equation*}
    q(x^{l(k+m+1)})-q(\bar x)\leq\frac{1}{\xi}\big(q(x^{l(k)})-q(x^{l(k+m+1)})\big) \quad \forall k\geq k_0,
\end{equation*}
and hence
\begin{equation*}
    q(x^{l(k+m+1)})-q(\bar x)\leq\frac{1}{1+\xi}\big(q(x^{l(k)})-q(\bar x)\big)\quad\forall k\geq k_0.
\end{equation*}
Since $\{q(x^{l(k)})\}_{k\in\mathbb N}$ is monotonically decreasing, it converges R-linearly to $q(\bar x)$.

\item $\theta\in(0,\frac12)$: then we have $1-2\theta \in (0,1)$ and $2\theta -1 <0$. Let $s:=1-(1+\xi)^{2\theta-1}\in(0,1)$. Since $\phi(t):=(1+\xi t)^{2\theta-1}$ is convex on $[0,1]$, we have $$(1+\xi t)^{2\theta-1}=\phi(t)\leq (1-t)\phi(0)+t\phi(1)=1-t+t(1+\xi)^{2\theta-1}=1-t+t(1-s)=1-s t$$ for all $t\in[0,1]$. Denoting $t:=\big(q(x^{l(k+m+1)})-q(\bar x)\big)^{1-2\theta}$, then \eqref{Eq:Relq} implies
\begin{equation*}
    q(x^{l(k)})-q(\bar x)\geq\big(q(x^{l(k+m+1)})-q(\bar x)\big)(1+\xi t) \quad \forall k\geq k_0.
\end{equation*}
Since $2\theta-1<0$, it follows that
\begin{equation*}
\begin{aligned}
    \big(q(x^{l(k)})-q(\bar x)\big)^{2\theta-1} &\leq\frac{1}{t}(1+\xi t)^{2\theta-1}\leq\frac{1}{t}-s\\
    &=\big(q(x^{l(k+m+1)})-q(\bar x)\big)^{2\theta-1}-s.
\end{aligned}
\end{equation*}
Hence, $\big(q(x^{l(k)})-q(\bar x)\big)^{2\theta-1}$ increases by at least $s$ every $m+1$ iterations, so that
\begin{equation*}
    \big(q(x^{l(k)})-q(\bar x)\big)^{2\theta-1}\geq\left\lfloor\frac{k-k_0}{m+1}\right\rfloor s\geq\frac{s}{2(m+1)}\,k \quad \forall \ \text{sufficiently large} \ k,
\end{equation*}
i.e., $q(x^{l(k)})-q(\bar x)\leq\eta_1k^{-\frac{1}{1-2\theta}}$ with $\eta_1:=\big(\frac{2(m+1)}{s}\big)^{\frac{1}{1-2\theta}}$.
\end{itemize}}
 It remains to verify the convergence rate with respect to the sequence $\{x^k\}_{k\in \mathbb N}$. For convenience, we first define 
\begin{equation*}
\begin{aligned}
a:=\frac{m+1}{3}\sqrt{\frac{2}{\delta \gamma_{\min}}}+c_{\hat k}, \quad
b:=(m+1)\big( \frac{\tau_1}{3}+\tau_2\big).
\end{aligned}
\end{equation*}
We now consider the different cases of $\theta$.
\begin{itemize}
\item $\theta=1$: Since
$\{q(x^{l(k)})\}_{k\in \mathbb N}$ converges to $q(\bar x)$ in finite steps, then $\{x^k\}_{k\in \mathbb N}$ also converges to $\bar x$ in finite steps.
\item $\theta\in [1/2,1)$: for all $k \geq k_0$ and $j>k$,  \eqref{Eqnon:maxInd-2} implies that
\begin{equation*}
\begin{aligned}
\|x^k-x^j\| &\leq \sum_{i=k}^{j}\|x^{i+1}-x^i\| \leq a \sqrt{q(x^{l(k-m-1)})-q(\bar x)}+bc \big(q(x^{l(k)})-q(\bar x) \big)^{\theta}\\
&\leq (a+bc)\big(q(x^{l(k-m-1)})-q(\bar x)\big)^{\frac{1}{2}}.
\end{aligned}
\end{equation*}
Note that $\{q(x^{l(k)})\}_{k\in \mathbb N}$ R-linearly converges to $q(\bar x)$,  then $\{x^k\}_{k\in \mathbb N}$ R-linearly converges to $\bar x$ (by taking $j\to \infty$).

\item $\theta\in (0, 1/2)$: for all $k \geq k_0$ and $j>k$, \eqref{Eqnon:maxInd-2} implies that
\begin{equation*}
\begin{aligned}
\|x^k-x^j\| &\leq \sum_{i=k}^{j}\|x^{i+1}-x^i\| \leq a \sqrt{q(x^{l(k-m-1)})-q(\bar x)}+bc \big(q(x^{l(k)})-q(\bar x) \big)^{\theta}\\
&\leq (a+bc)\big(q(x^{l(k-m-1)})-q(\bar x)\big)^{\theta}.
\end{aligned}
\end{equation*}
Note that there exists some constant $\eta_1$ such that
\begin{equation*}
q(x^{l(k)})-q(\bar x) \leq \eta_1 k^{\frac{1}{2\theta-1}} \quad \forall \ \text{sufficiently large}\ k,
\end{equation*}
then
\begin{equation*}
\|x^k-x^j\| \leq (a+b{c})\eta_1^{\theta}(k-m-1)^{\frac{\theta}{2\theta-1}}\leq \eta_2k^{\frac{\theta}{2\theta-1}} \quad \forall \ \text{sufficiently large} \ k,
\end{equation*}
where $\eta_2:=2^{\frac{\theta}{1-2\theta}}(a+b{c})\eta_1^{\theta}$, and the last inequality is due to $k-m-1 \geq \frac{k}{2}$ when $k$ is large enough. Taking $j\to \infty$ yields the desired result.

\end{itemize}
This completes the proof.
\end{proof}
\section{Numerical experiments}\label{Sec:Num}
This section investigates the performance of the Grippo-type NPG in comparison with the corresponding ZH-type NPG and PG on the image restoration and dictionary learning problems. All experiments were implemented in \textsc{MATLAB R2023B} on a MacBook Air (Apple M4, 24 GB RAM) running macOS Sonoma. 

All test problems used the following parameters:
\begin{equation*}
    \tau:=2, \ \delta:=10^{-4}, \ \gamma_{\min}:=10^{-10}, \ \gamma_{\max}:=10^{10}.
\end{equation*}
When $k=0$, the initial value was chosen as $\gamma_0^0=P_{[\gamma_{\min}, \gamma_{\max}]} \left( \|\nabla f(x^0)\|_{\infty}\right)$. For each iteration $k\geq 1$, the corresponding initial value was computed using the Barzilai and Borwein strategy \cite{barzilai1988two}:
\begin{equation*}
    \gamma_k^0:=P_{[\gamma_{\min}, \gamma_{\max}]} \left(\frac{\left<\Delta x^k, \Delta h^k\right>}{\left<\Delta x^k, \Delta x^k\right>}\right),
\end{equation*}
where $\Delta x^k := x^k-x^{k-1}$ and $\Delta h^k:=\nabla f(x^k)-\nabla f(x^{k-1})$. We adopt the following termination criterion to measure stationarity:
\begin{equation*}
    \|\gamma_{k-1} (x^{k-1}-x^k)- \nabla f(x^{k-1})+\nabla f(x^k)\| \leq \varepsilon.
\end{equation*}
The exact value of $\varepsilon$ will be specified for each test problem. 

Regarding the line-search scheme, for the Grippo-type NPG (GLL-PG), we set the memory parameter to $m=10$. Note that $m=0$ reduces to the monotone proximal gradient method (M-PG). For the ZH-type NPG (ZH-PG), we fixed the averaging parameters as $p_k:=0.5$ for all $k\in \mathbb N$.

\subsection{Image restoration}
Image restoration problems arise in a wide range of applications, including medical imaging and autonomous driving. The goal is to reconstruct the original image from a degraded observation, which can be formulated as
\begin{equation*}
    \min_{x\in \mathbb R^n}\ \|Ax-b\|,
\end{equation*}
where $A\in \mathbb R^{m\times n}$ denotes the blurring matrix, $b\in \mathbb R^m$ is the observed image, and $x\in \mathbb R^n$ is the underlying image. To improve robustness against noise, we consider the following $\ell_p$-regularized least-squares problem
\begin{equation*}
      \min_{x\in \mathbb R^n}\ q(x):=\frac{1}{2}\|Ax-b\|^2+\alpha \|x\|_p^p,
\end{equation*}
where $\alpha>0$ is the regularization weight and $p\in (0,1)$ controls the sparsity-promoting $\ell_p$-quasi norm. Note that the objective function satisfies the KL property, and the proximal operator of the $\ell_p$-quasi norm with $0<p<1$ has been investigated in \cite{chen2016computing}.

We test the above three algorithms on the $128 \times 128$ Cameraman image. The observed image is generated by first applying a blurring operator and then contaminating the result with additive Gaussian white noise, corresponding to a signal-to-noise ratio (SNR) of 60 $\mathrm{dB}$. The blurring kernel is chosen as a two-dimensional Gaussian,
\begin{equation*}
    a(i,j)=e^{-2(i/3)^2-2(j/3)^2},
\end{equation*}
which is truncated to have a support size of $7 \times 7$, following the approach in \cite[Section~4]{chen2010smoothing}.

We first chose $\alpha\in \{0.001, 0.0001\}$ and $p\in \{0.1, 0.5, 0.9\}$. For each setting, we set the starting point as $x^0=0.1*\text{ones}(n,1)$ and the tolerance parameter as $\varepsilon=10^{-3}$. The results are reported in \Cref{tab:Cameraman1}, where ``Alg.'' and ``Iter.'' denote the algorithm and the number of iterations, respectively. Moreover, ``$q_{\text{val.}}$'' represents the objective value at the final iterate. 

\begin{table}[htbp]
\centering
\begin{tabular}{cccccc}
\hline
$(\alpha, p)$ & Alg. & Iter. & Time\ (s) & $q_{\text{val.}}$ & PSNR\ (dB)\\
\hline
\multirow{3}{*}{$(10^{-3}, 0.1)$} & GLL-PG & 398 & 3.60 & 13.09& 25.54 \\
& M-PG & 198 & 2.55 & 13.28 &  25.93\\
& ZH-PG & 215 & 2.14 & 13.29 & 25.92 \\
\hline
\multirow{3}{*}{$(10^{-4}, 0.1)$} & GLL-PG & 33 & 0.32 & 1.45& 27.24 \\
 & M-PG & 32 & 0.71 & 1.46 &  27.06\\
 & ZH-PG & 22 & 0.25 & 1.46 &  26.89 \\
\hline
\multirow{3}{*}{$(10^{-3}, 0.5)$} & GLL-PG & 958 & 12.05 & 9.86& 24.05 \\
 & M-PG & 130 & 5.14 & 10.12 &  26.90\\
 & ZH-PG & 237 & 5.46 & 10.05 & 26.60 \\
\hline
\multirow{3}{*}{$(10^{-4}, 0.5)$} & GLL-PG & 44 & 0.46 & 1.03& 27.52 \\
 & M-PG & 26 & 0.57 & 1.04 &  26.98\\
 & ZH-PG & 27 & 0.25 & 1.04 & 27.05 \\
 \hline
\multirow{3}{*}{$(10^{-3}, 0.9)$} & GLL-PG & 46 & 1.08 & 7.74& 26.99 \\
 & M-PG & 33 & 2.34 & 7.75 &  26.91\\
 & ZH-PG & 33 & 0.71 & 7.74 & 26.96 \\
 \hline
 \multirow{3}{*}{$(10^{-4}, 0.9)$} & GLL-PG & 20 & 0.24 & 0.79& 26.92 \\
 & M-PG & 19 & 0.52 & 0.79 &  26.90\\
 & ZH-PG & 21 & 0.35 & 0.79 & 26.98 \\
 \hline
\end{tabular}
\caption{Restoration results of the Cameraman image with different values of $\alpha$ and $p$.}
\label{tab:Cameraman1}
\end{table}

\Cref{tab:Cameraman1} illustrates that the objective values obtained by GLL-PG are never larger than those attained by M-PG and ZH-PG, although GLL-PG may require more iterations and computational time in some cases. According to the PSNR values, the best restoration quality of GLL-PG and ZH-PG is achieved when $(\alpha, p)=(10^{-4}, 0.5)$. It is worth noting that GLL-PG obtains the highest PSNR value among the three algorithms, indicating that GLL-PG is capable of achieving high-quality image restoration with better objective reduction.

\begin{figure}[htbp]
\centering
\includegraphics[width=0.9\textwidth]{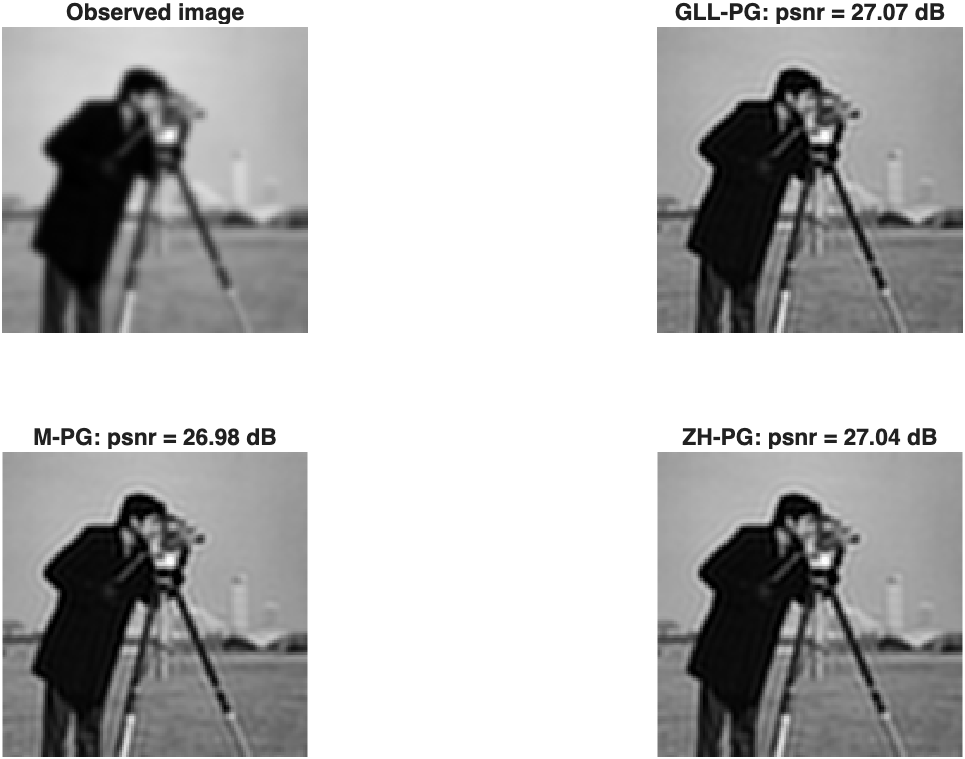}
\caption{Restored Cameraman images produced by GLL-PG, M-PG, and ZH-PG with $(\alpha,p)=(10^{-4},0.5)$ after 26 iterations.}
\label{fig:Cameraman_restore}
\end{figure}

Moreover, for the case $(\alpha, p)=(10^{-4}, 0.5)$, we set the maximum number of iterations to $26$, which corresponds to the number of iterations required for the M-PG algorithm to terminate, instead of using the aforementioned stopping criterion. The design is intended to ensure a fair comparison by introducing the same computational budget, under which M-PG converges, whereas GLL-PG and ZH-PG do not. The restored images obtained by the three algorithms are presented in \Cref{fig:Cameraman_restore}. It shows that GLL-PG achieves the best restoration performance despite not having fully converged, while M-PG has already converged.
\subsection{Dictionary learning}
Dictionary learning seeks to represent data as linear combinations (typically sparse) of atoms from an overcomplete dictionary. More specifically, given samples $y_1, y_2, \ldots, y_m \in \mathbb R^n$, the goal is to learn a dictionary consisting of $l$ atoms $d_1, d_2, \ldots, d_l \in \mathbb R^n$ such that each sample $y_j$ can be approximated by a linear combination of these atoms via a sparse coefficient vector $c_j\in \mathbb R^l$. By introducing the stacked matrices $Y\in \mathbb R^{n \times m}$, $D\in \mathbb R^{n \times l}$, and $C\in \mathbb R^{l \times m}$, the resulting optimization problem is
\begin{equation*}
\begin{aligned}
    \min_{D,C}&\ \frac{1}{2}\|Y-DC\|^2_F+\lambda \|C\|_0\\
    \text{s.t.}&\ \|d_j\|_2=1 \quad \forall j=1, \ldots,l,
    \end{aligned}
\end{equation*}
where $\|C\|_0$ denotes the number of nonzero entries in $C$, and $\lambda>0$ is the regularization parameter controlling the sparsity level. Introducing the indicator function $\mathcal I_{\mathcal S}(\cdot)$ with $\mathcal S:=\{ D\in \mathbb R^{n \times l} \,|\, \|d_j\|_2=1, \ j=1,\ldots,l\}$, the problem can be reformulated as
\begin{equation*}
\min_{D,C} \ \frac{1}{2}\|Y-DC\|^2_F+\lambda \|C\|_0 + \mathcal I_{\mathcal S} (D).
\end{equation*}
Note that the objective function satisfies the KL property. Moreover, the subproblems in \Cref{Alg:maxNonMonotoneProxGrad} are separable with respect to $D$ and $C$. The corresponding proximal operators associated with the $\ell_0$-regularizer and the indicator function $\mathcal I_{\mathcal S}$ admit closed-form expressions, although not unique. 

\begin{figure}[htbp]
    \centering
    \begin{subfigure}[t]{0.45\textwidth}
        \centering
        \includegraphics[width=1.1\textwidth]{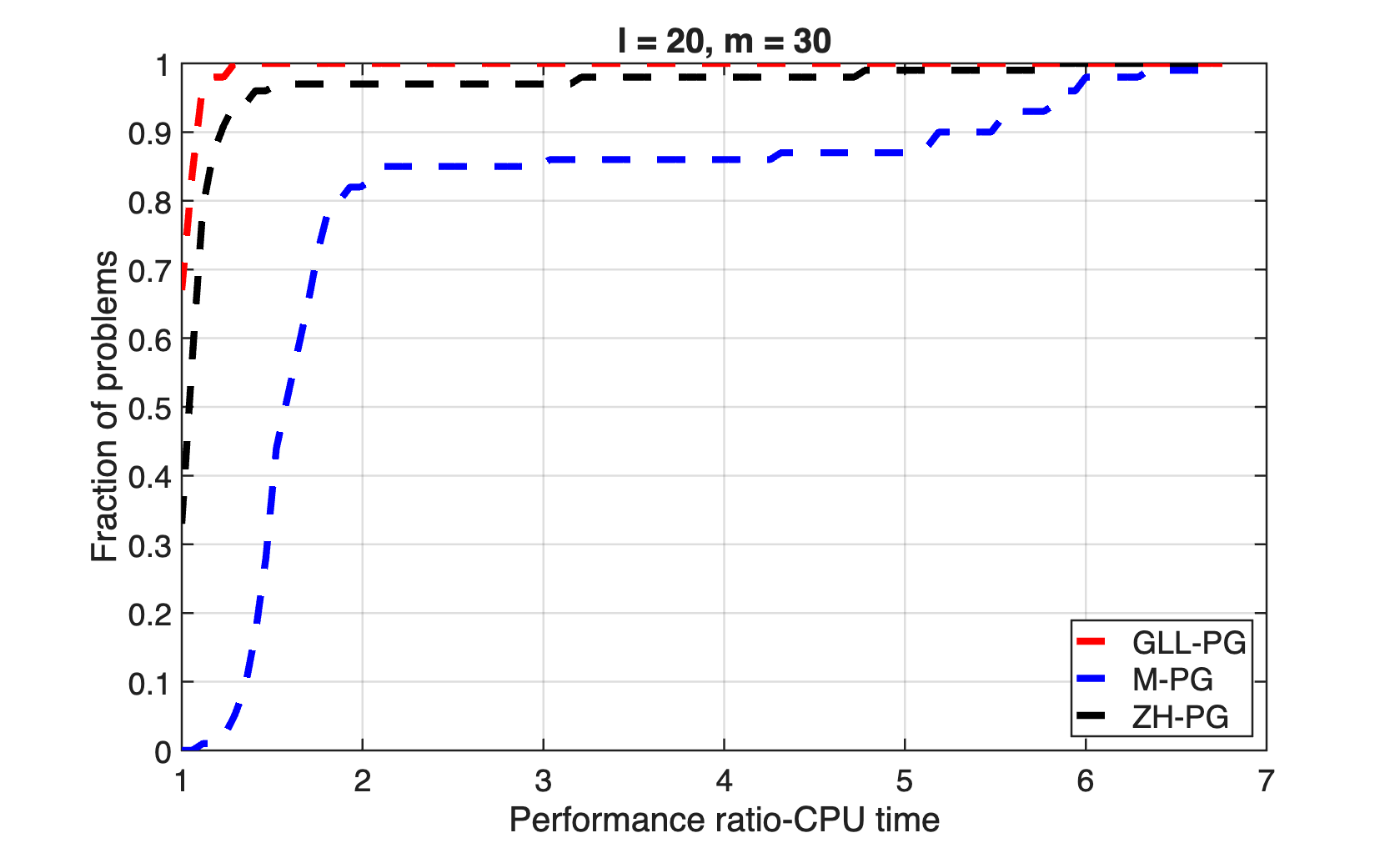}
    \end{subfigure}
    \begin{subfigure}[t]{0.45\textwidth}
        \centering
        \includegraphics[width=1.1\textwidth]{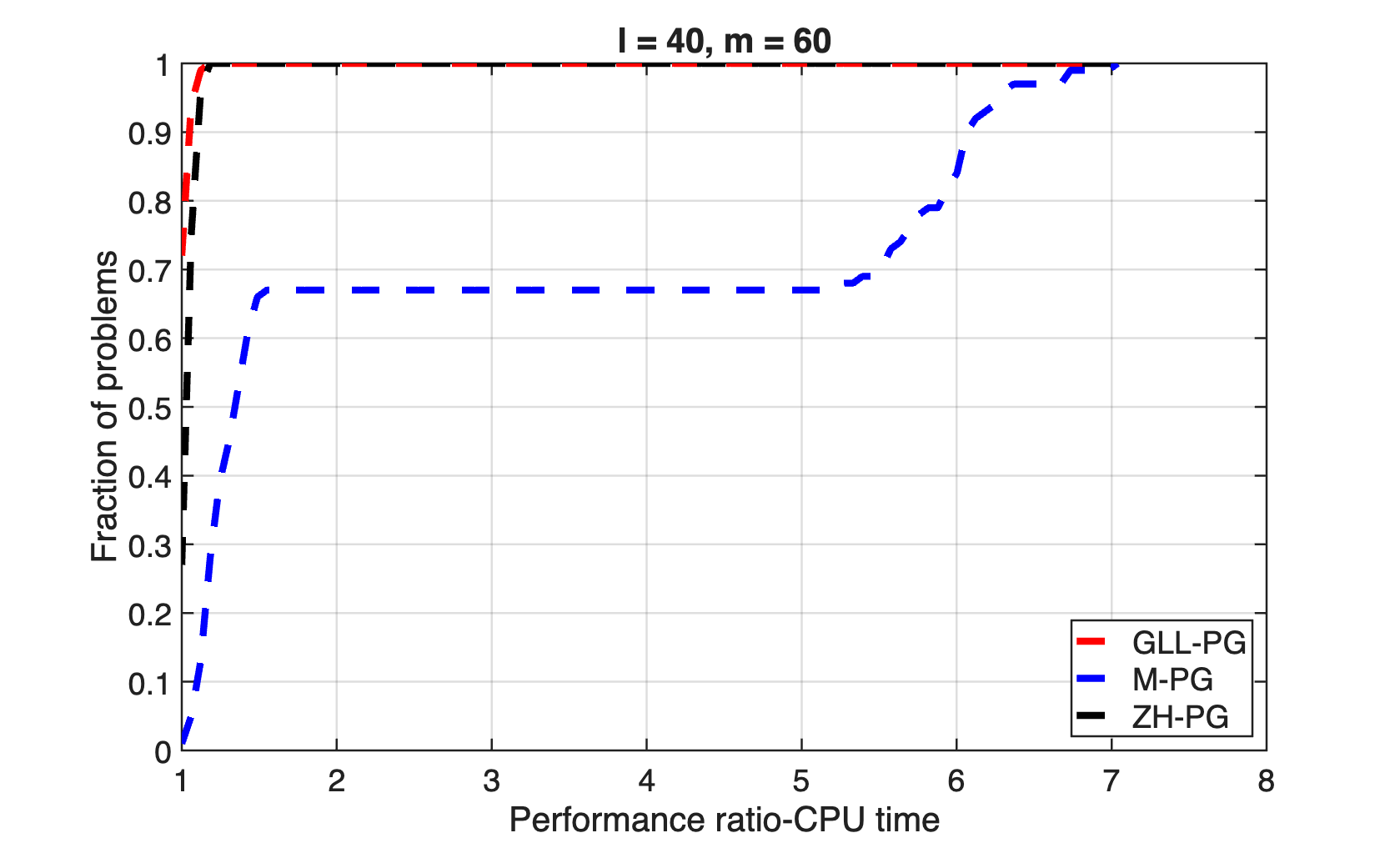}
    \end{subfigure}
    \caption{Numerical results of experiments on 100 randomly generated dictionary learning problems under two settings:  $l=20, m=30$ and $l=40, m=60$, running GLL-PG, M-PG, and ZH-PG.}\label{Fig:dic}
\end{figure}

In this example, we set $n=10$, $(l,m)\in \{(20,30), (40,60)\}$. We adopt the same procedure as in \cite[Section~5]{de2023proximal} to generate the samples. Specifically, a dictionary $D\in \mathbb R^{n\times l}$ was constructed with entries drawn independently from a standard normal distribution, and each column is subsequently normalized to have unit norm. Then, a coefficient matrix $C\in \mathbb R^{l\times m}$ was generated randomly, where each column has $N=3$ nonzero entries sampled from a normal distribution, with their positions chosen uniformly at random. Finally, we define the sample matrix as $Y:=DC$. For each case of $l$ and $m$, we implemented the three algorithms on 100 random test problems, which were initialized with normally distributed $D$ and zero matrix $C$, the tolerance was set as $\varepsilon:=10^{-4}$. We considered efficiency (runtime) of the three algorithms in the form of performance profiles \cite{dolan2002benchmarking} in \Cref{Fig:dic}.

As illustrated in \Cref{Fig:dic}, GLL-PG consistently exhibits the lowest computational cost. As $l$ and $m$ increase, the performance of ZH-PG improves, whereas that of M-PG deteriorates. Meanwhile, the algorithms were terminated whenever the stepsize (${1}/{\gamma_k}$) in \Cref{Alg:maxNonMonotoneProxGrad} became smaller than $10^{-20}$. For the case $(l,m)=(20,30)$, M-PG terminated prematurely in 14 out of 100 runs, ZH-PG in 2 runs, while GLL-PG experienced no such termination. For the larger setting $(l,m)=(40,60)$, M-PG terminated 33 times, whereas neither ZH-PG nor GLL-PG encountered premature termination. We conclude that GLL-PG is more robust and less sensitive to changes in the problem dimensionality.

\section{Conclusion}\label{Sec:con}
This manuscript first established the subsequential convergence of Grippo-type NPG under the same assumptions as those required for ZH-type NPG, thereby showing that Grippo-type NPG does not require more restrictive conditions. Furthermore, under the KL property of the objective function, the convergence of the whole sequence of Grippo-type NPG was proved by only assuming local Lipschitz continuity of the gradient of the smooth component, significantly weakening the classical global smoothness requirement. {In contrast to the analyses in \cite{doi:10.1137/22M1469663, kanzow2025convergence, qian2025convergence}, no partition of the index set is needed.} Although the proofs are technical, the analysis significantly broadens the applicability of Grippo-type NPG to real-world problems by imposing the local Lipschitz continuity assumption, where we did not require that $g$ is bounded from below by an affine function and $q$ (or $g$) is continuous. Moreover, the manuscript provides a unified and reusable framework for the convergence analysis of Grippo-type NPG. 

{Note that the existing convergence analyses of ZH-type NPG under the KL property \cite{kanzow2025convergence, qian2025convergence} still rely on a partition of the index set. Whether such a partition can also be avoided for ZH-type NPG, and whether both types of NPG can be treated in a unified framework, remain interesting topics for future work.}

\section*{Acknowledgements}

The authors thank Manuel Schaller for helpful discussions on the dictionary learning problem. Xiaoxi Jia gratefully acknowledges funding by the European Social Fund (ESF Plus) and the Free State of Saxony through the project MORE-KIBA.

\bibliographystyle{habbrv}
\bibliography{references}

\end{document}